\documentclass[12pt,a4paper]{amsart}
\usepackage[left=2.5cm,right=2.5cm,top=2cm,bottom=2cm,includehead,includefoot]{geometry}
\usepackage{graphicx}
\usepackage{lmodern}
\usepackage[dvipsnames]{xcolor}
\usepackage[
     style=alphabetic,
     backend=biber,
     maxnames=99,
     backref
 ]{biblatex}
\usepackage{amsmath,mathtools}
\numberwithin{equation}{section}
\usepackage{amsthm,thmtools}
\usepackage{amssymb}
\usepackage{enumitem}
\setlist[enumerate]{label=\textup{(\roman*)}}
\usepackage{bm}
\usepackage{tikz}
\usepackage{csquotes}
\usepackage{microtype}
\usepackage{silence}
\usepackage[colorlinks,hypertexnames=false]{hyperref}
\usetikzlibrary{arrows.meta,decorations.markings,calc,shapes.geometric}

\makeatletter
\renewcommand*\env@matrix[1][*\c@MaxMatrixCols c]{%
  \hskip -\arraycolsep
  \let\@ifnextchar\new@ifnextchar
  \array{#1}}
\makeatother

\declaretheorem[numberwithin=section]{theorem}
\declaretheorem[numberlike=theorem]{lemma, corollary, proposition}
\declaretheorem[numberlike=theorem,style=definition]{definition}
\declaretheorem[numberlike=theorem,style=remark,qed={$\diamondsuit$}]{example}
\declaretheorem[numberlike=theorem,style=remark]{remark}

\newcommand{\num}{\operatorname{num}}
\newcommand{\denom}{\operatorname{denom}}

\makeatletter
\renewcommand{\@mkboth}[2]{}
\makeatother

\newcommand{\cubescale}{0.8}   

\tikzset{
  cube/.style={scale=\cubescale,
    x={(3.4cm,0cm)}, y={(2.2cm,1.3cm)}, z={(0cm,3.4cm)}},
  schlegel/.style={scale=\cubescale},
  arrowpos/.initial=0.55,
  edge/.style={thick, postaction={decorate},
    decoration={markings, mark=at position \pgfkeysvalueof{/tikz/arrowpos}
                with {\arrow{Stealth[length=2.8mm]}}}},
  hidden/.style={edge, densely dashed},
  vtx/.style={circle, inner sep=1.7pt},
  nedot/.style={circle, fill=red, draw=red, inner sep=0pt, minimum size=5pt},
 pmsquare/.style={rectangle, draw=red, inner sep=0pt, minimum size=5pt},
  tmstar/.style={star, star points=5, star point ratio=2.2, fill=red, draw=red, inner sep=0pt, minimum size=8pt},  lab/.style={font=\footnotesize},
}

\newcommand{\cubecoords}{%
  \coordinate (O)  at (0,0,0);  \coordinate (A)  at (1,0,0);
  \coordinate (a)  at (0,1,0);  \coordinate (B)  at (1,1,0);
  \coordinate (al) at (0,0,1);  \coordinate (C)  at (1,0,1);
  \coordinate (b)  at (0,1,1);  \coordinate (D)  at (1,1,1);
  \node[lab, below,      inner sep=2pt] at (0.22,0,0) {$x_1$};
  \node[lab, above left, inner sep=1pt] at (0,0.3,0)  {$x_2$};
  \node[lab, left,       inner sep=2pt] at (0,0,0.72) {$x_3$};}

\newcommand{\marksink}[1]{\expandafter\def\csname ne@#1\endcsname{}}
\newcommand{\vcol}[1]{\expandafter\ifx\csname ne@#1\endcsname\relax black\else red\fi}
\newcommand{\cubevertex}[3]{%
  \edef\tmpcol{\vcol{#1}}%
  \expandafter\ifx\csname ne@#1\endcsname\relax
    \node[vtx, fill=black] at (#1) {};   
  \else
    \node[nedot] at (#1) {};            
  \fi
  \node[lab, #2, text=\tmpcol] at (#1) {#3};}
\newcommand{\cubevertices}[1]{%
  \cubevertex{O}{below left}{$(0,0,0)$}
  \cubevertex{A}{below right}{$(A_1,0,0)$}
  \cubevertex{a}{above left, xshift=-2pt}{$(0,B_1,0)$}
  \cubevertex{B}{right}{$(A_2,B_3,0)$}
  \cubevertex{al}{left}{$(0,0,C_1)$}
  \cubevertex{C}{below right, inner sep=1.2pt}{$(A_3,0,C_2)$}
  \cubevertex{b}{above}{$(0,B_2,C_3)$}
  \cubevertex{D}{right}{$(A_4,B_4,C_4)$}
  \node[lab, anchor=north] at ($(O)!0.5!(A) + (0,-0.9cm)$) {#1};}

\newcommand{\schlegelcube}[1]{%
  \coordinate (O)  at (0,0);        \coordinate (A)  at (4.4,0);
  \coordinate (al) at (0,4.4);      \coordinate (C)  at (4.4,4.4);
  \coordinate (a)  at (1.25,1.25);  \coordinate (B)  at (3.15,1.25);
  \coordinate (b)  at (1.25,3.15);  \coordinate (D)  at (3.15,3.15);
  \coordinate (x1=0) at (0.625,2.2);  \coordinate (x1=1) at (3.775,2.2);
  \coordinate (x3=0) at (2.2,0.625);  \coordinate (x3=1) at (2.2,3.775);
  \coordinate (x2=1) at (2.2,1.75);
  \coordinate (t) at (2.2,2.6);  \coordinate (t1) at (1.85,2.6);  \coordinate (t2) at (2.55,2.6);
  \draw[thick, densely dashed] (a)--(B)--(D)--(b)--cycle (O)--(a) (A)--(B) (C)--(D) (al)--(b);
  \draw[thick, line join=round] (O)--(A)--(C)--(al)--cycle;
  \node[lab, below, inner sep=2pt] at (0.75,0) {$x_1$};
  \node[lab, below right, inner sep=1pt] at (0.62,0.62) {$x_2$};
  \node[lab, left,  inner sep=2pt] at (0,3.17) {$x_3$};
  \node[lab, anchor=north] at (2.2,-0.45) {#1};}
\newcommand{\NE}[1]{\foreach \p in {#1} {\node[nedot] at (\p) {};}}       
\newcommand{\pmNE}[1]{\foreach \p in {#1} {\node[pmsquare] at (\p) {};}}  
\newcommand{\tmNE}[1]{\foreach \p in {#1} {\node[tmstar] at (\p) {};}}    
\newcommand{\CC}{\mathbb{C}}
\newcommand{\Oh}{\mathcal O}
\newcommand{\Pd}{\mathbb{P}^{\bm{d}}}
\newcommand{\PP}{\mathbb{P}}
\newcommand{\pr}{\mathrm{pr}}

\newcommand{\RR}{\mathbb{R}}
\newcommand{\ZX}{\mathcal{Z}_\mathrm{X}}
\newcommand{\ZZ}{\mathbb{Z}}
\DeclareMathOperator{\sgn}{sgn} 
\DeclareMathOperator{\supp}{supp} 
\DeclareMathOperator{\Res}{Res} 

\DeclareMathOperator{\rk}{rank}

\title[Nash discriminants and generic binary games]{\texorpdfstring{Nash discriminants and the maximum number of\\Nash equilibria of binary games}{Nash discriminants and the maximum number of Nash equilibria of binary games}}

\author{Leonie Kayser}
\address[Leonie Kayser]{University of Bern, Switzerland}
\email{leonie.kayser@unibe.ch}

\author{Ju\v{s} Kocutar}
\address[Ju\v{s} Kocutar]{TU Berlin, Germany}
\email{j.kocutar@campus.tu-berlin.de}

\author{Manuela Verdonck}
\address[Manuela Verdonck]{University of Oxford, UK}
\email{manuela.verdonck@st-hildas.ox.ac.uk}



\date{}

\begin{document}

\begin{abstract}
 We give a short proof of the theorem of Jahani and von Stengel that the maximum number of Nash equilibria for generic 3-player binary games, i.e.\ games in which every player has two pure strategies, is $9$. We show that the maximum for generic 4-player binary games is $45$, which disproves a conjecture of Hertling and Vujić. We also prove that normal-form games of format $(2,3,3)$ whose Nash equilibrium scheme consists of two double points lie in the singular locus of the Nash discriminant variety. This differs from games of format $(2,2,2)$, for which the singular locus consists of games whose Nash equilibrium scheme has a positive-dimensional component.
\end{abstract}

\maketitle

\section{Introduction}

We study the set of Nash equilibria of an $n$-player normal-form game. A \emph{Nash equilibrium} is a tuple $(p^{(1)}, \dots, p^{(n)})$ of mixed strategies for each player, probability vectors $p^{(i)} \in \Delta_{d_i-1} \subset \RR^{d_i}$,  such that no player can increase their payoff by varying only their strategy $p^{(i)}$.
The collection of all Nash equilibria forms a semi-algebraic set in the polytope given by the product of the players' probability simplices. This set is always non-empty \cite{nash1951noncooperative} and generically it is finite of odd cardinality \cite{wilson1971computing, Harsanyi1973Oddness}.

A Nash equilibrium is \emph{totally mixed} if each coordinate $p^{(i)}_j$ of every player's mixed strategy is positive. 
The set of totally mixed Nash equilibria is an algebraic set intersected with the relative interior of the product of probability simplices. Using the polynomials defining this algebraic set, McKelvey \& McLennan \cite{mckelvey1997maximal} found the maximum number of totally mixed equilibria for generic games.

In this article, we explore the set of Nash equilibria in two different directions. On the one hand, we focus on the totally mixed part, studying the Nash equilibrium scheme of very special games. On the other hand, we investigate generic binary games and the maximum number of all Nash equilibria they can have.

\subsection{Special games}

The starting point of the paper \cite{abo2025vector} by Abo, Portakal \& Sodomaco is to consider the polynomials defining the totally mixed Nash equilibria as a global section of a certain vector bundle $E$ on a multiprojective space. The \emph{Nash equilibrium scheme} is then defined as the zero scheme of this section. The set of totally mixed Nash equilibria hence becomes the intersection of the Nash equilibrium scheme with the relative interior of the product of the probability simplices.

Generically, the Nash equilibrium scheme is, depending on the format, either a reduced set of points of the multiprojective space or empty. In the first case, one defines the \emph{Nash discriminant variety}, which parametrises games whose Nash equilibrium scheme is not a reduced zero-dimensional scheme. In the second case, the \emph{Nash resultant variety} parametrises the games whose Nash equilibrium scheme is non-empty.

The authors extensively study the Nash discriminant variety for games of format $(2,2,2)$ and determine that it is an irreducible hypersurface in the space of normalised payoffs \cite[Section 3.2]{abo2025vector}. They compute its singular locus and prove that it consists of games whose Nash equilibrium scheme contains a positive-dimensional component. Consequently, its smooth locus consists precisely of games whose Nash equilibrium scheme is one double point.

This raises the question of whether, for other balanced formats, the singular locus of the Nash discriminant variety consists of games whose Nash equilibrium scheme has a positive-dimensional component. We find that this is not the case. Specifically, we show that for the format $(2,3,3)$, the games whose Nash equilibrium scheme consists of two double points lie in the singular locus of the Nash discriminant variety (\autoref{thm:233-double-point}), and we prove that such games exist (\autoref{section singular locus}).

\subsection{Generic binary games}

In the second part of the article, we shift our attention to the question of the maximum number of Nash
equilibria of generic games. A first upper bound depending on the format is given by Vidunas \cite{vidunas2017counting} and is proved using the result of McKelvey \& McLennan on each face of the product of the probability simplices.

We call a game \emph{binary} if every player has two strategies ($p^{(i)} \in \Delta_1 \cong [0,1]$), and denote by $\mu(n)$ the \emph{maximum number} of Nash equilibria of generic binary $n$-player games. It is easy to see that $\mu(2) = 3$, and it seems to be a folklore result that $\mu(3) = 9$ \cite[Remark~5.6]{vidunas2017counting}, formally proven by Jahani \& von Stengel \cite[Theorem 2.9]{jahani2024advanced} using index theory. We give a new and shorter proof of this result in \autoref{sec:proofMu3=9}.

In a recent paper, Hertling \& Vujić \cite{hertling2026maximal} constructed a family of binary games for an arbitrary number of players which achieves more than half of Vidunas' upper bound \cite{vidunas2017counting}. They also conjecture that this construction is optimal, which in particular would imply $\mu(4)= 37$. 
We refute this conjecture and show that instead $\mu(4) = 45$. Specifically, we show that $\mu(4)\leq 45$ (\autoref{lemma: 2222 upper bound 45}) by using the McKelvey--McLennan bound and a stronger version of $\mu(3) = 9$ (\autoref{lemma: upper bounds nash config}). We then exhibit a 4-player binary game which has 45 Nash equilibria and show that all 45 equilibria remain under small perturbations of the payoffs.

\begin{remark}
Our results were obtained in September 2026 at the Dive Into Research Dresden summer research school and during the month that followed. While we were in the process of writing the article, Ivan Bešević independently proved that $43\leq \mu(4) \leq 45$ \cite{zenodo.24729824} and $\mu(4) =45$ \cite{hexagon:2612.00188v1} in December.
\end{remark}

This paper is structured as follows: In \autoref{sec:prelim} we introduce the notation and background from algebraic game theory. In Part 1 (\autoref{sec:special233games}) we construct games in the singular locus of the Nash discriminant variety. In Part 2 we first investigate the Nash combinatorics of generic 3-player binary games (\autoref{sec:3player}) and then use this to find the maximum number of Nash equilibria of generic 4-player binary games (\autoref{sec:4player}).

\subsection*{AI usage statement}

AI tools have been used to assist with programming tasks and in the proofreading process. AI also provided an idea for improving the known upper bound for the maximum number of Nash equilibria for generic 4-player binary games (\autoref{lemma: 2222 upper bound 45}) and for simplifying the exposition in some parts. Usage of AI is acknowledged in the text.

\subsection*{Acknowledgements}
We thank the Max Planck Institute of Molecular Cell Biology and Genetics (MPI-CBG) for hosting the Dive into Research Dresden summer research school, during which this research was conducted. In particular, we would like to thank  Katherine Tung for mentoring and valuable feedback. We would also like to thank Irem Portakal for proposing this research project, as well as her and Luca Sodomaco for helpful discussions. This research event was funded by the DFG priority programme SPP 2458 \enquote{Combinatorial Synergies}. L.K.\ is supported by the SNSF project \enquote{Symmetry in Large Algebraic Structures} grant 10000940.

\section{Preliminaries}\label{sec:prelim}

In this section, we introduce the necessary definitions and notation from (algebraic) game theory. For reference see for example \cite[Chapter 4]{Laraki2019} \cite[Chapter 6.3]{sturmfels2002solving}. Notation-wise we follow the paper \cite{abo2025vector}.
For $n\in \ZZ_{>0}$ we write $[n]\coloneqq \{1,\ldots,n\}$.
\begin{definition}
A \emph{normal-form game of format $\bm{d} = (d_1, \ldots, d_n) \in \ZZ^n_{\geq 2}$} with set of players $[n]$, a \emph{$\bm{d}$-game} for short, consists of the following: each player $i \in [n]$ has a set of \emph{pure strategies $[d_i]$} and a payoff tensor $X^{(i)} \in \RR^{d_1\times \cdots \times d_n}$ whose entry $X^{(i)}_{j_1\ldots j_n}$ is the payoff of player $i$ under the pure strategy profile $(j_1,\ldots,j_n) \in \prod_{i=1}^n [d_i]$. We say the game is represented by $X = (X^{(1)},\ldots, X^{(n)})$.
\end{definition}

Examples of payoff tensors will be written in \emph{flattened} form: The first player indexes rows, the second the columns, the third the block, for example for $(2,2,2)$-games
\[
X^{(i)} = \begin{bmatrix}[cc|cc]
    X^{(i)}_{111} & X^{(i)}_{121} & X^{(i)}_{112} & X^{(i)}_{122} \\
    X^{(i)}_{211} & X^{(i)}_{221} & X^{(i)}_{212} & X^{(i)}_{222}
\end{bmatrix}.
\]

\begin{definition}\label{def: mixed strategy tuple}
Let $i \in [n]$ be a player of a $\bm{d}$-game. A \emph{mixed strategy} of player $i$ is a probability vector $p^{(i)}$ in the probability simplex
\[
\Delta_{d_i-1} \coloneqq \left\{(p^{(i)}_1, \ldots, p^{(i)}_{d_i}) : \sum_{j=1}^{d_i}p^{(i)}_j = 1,\; p^{(i)}_j \geq 0 \text{ for all }j \in [d_i] \right\}.
\]
A mixed strategy $p^{(i)}$ is a \emph{pure strategy} if there exists $j \in [d_i]$ such that $p^{(i)} = \mathrm{e}_j$. It is a \emph{totally mixed strategy} if it is in the relative interior $\Delta_{d_i-1}^\circ\subset \Delta_{d_i-1}$ of the probability simplex, which consists of the points with all coordinates positive. A \emph{mixed strategy tuple} is an element of the product $ \Delta_{d_1-1}\times \cdots \times \Delta_{d_n-1}$.
\end{definition}

Mixed strategies model the behaviour that each player can choose their strategy according to a probability; pure then means resorting to a single strategy all the time, while totally mixed is the case that all strategies occur with positive probability.
Given a mixed strategy tuple $p$, the expected payoff of player $i$ is obtained by extending the pure payoffs in the payoff tensor $X^{(i)}$ multilinearly.
\begin{definition}
For a mixed strategy tuple $p = (p^{(1)}, \ldots, p^{(n)}) \in \Delta_{d_1-1}\times \cdots \times \Delta_{d_n-1}$, the \emph{expected payoff} of player $i$ equals
\[
\pi_i(p) \coloneqq \sum_{j_1 = 1}^{d_1}  \cdots \sum_{j_n = 1}^{d_n} X^{(i)}_{j_1 \ldots j_n}p_{j_1}^{(1)} \cdots p_{j_n}^{(n)}.
\]
\end{definition}

We are interested in Nash equilibria, NE for short, in which each player's mixed strategy maximises its expected payoff given that the strategies of the other players are fixed.

\begin{definition}\label{def:NEprelim}
Given a format $\bm{d}$ and a game $X$, a point $p_* \in \Delta_{d_1-1}\times \cdots \times \Delta_{d_n-1}$ is called a \emph{Nash equilibrium} if for all $i\in [n]$ and all $p^{(i)}\in \Delta_{d_i-1}$ we have \[
\pi_i(p_*)\geq \pi_i(p_*^{(1)},\ldots,p^{(i)},\ldots, p_*^{(n)}).
\]
There are three types of Nash equilibria:
\begin{enumerate}
\item \emph{totally mixed Nash equilibria} (tmNE): every player plays a totally mixed strategy;
\item \emph{pure Nash equilibria}: every player plays a pure strategy;
\item \emph{partially mixed Nash equilibria} (pmNE): all other Nash equilibria.
\end{enumerate}
\end{definition}

For $i\in [n]$ we write $p_{-i} = (p^{(1)}, \ldots, p^{(i-1)}, p^{(i+1)}, \ldots, p^{(n)})$ and by a slight abuse of notation $p = (p^{(i)},p_{-i})$. The expected payoff of player $i$ when it plays its $k$-th pure strategy against $p_{-i}$ is 
\[
f^{(i)}_k(p_{-i}) \coloneqq \sum_{j_1 = 1}^{d_1} \cdots \sum_{j_{i-1} = 1}^{d_{i-1}} \sum_{j_{i+1} = 1}^{d_{i+1}} \cdots \sum_{j_n = 1}^{d_n} X^{(i)}_{j_1 \ldots j_{i-1}k j_{i+1}\ldots j_n}p_{j_1}^{(1)}\cdots p_{j_{i-1}}^{(i-1)}p_{j_{i+1}}^{(i+1)} \cdots p_{j_n}^{(n)},
\]
so that $\pi_i(p) = \sum_{k \in [d_i]}p^{(i)}_kf^{(i)}_k(p_{-i})$. The following proposition gives an algebraic way to compute Nash equilibria of a game \cite[Theorem 6.4]{sturmfels2002solving}, \cite[Proposition 4.9.1]{Laraki2019}.
\begin{proposition}
A mixed strategy tuple $p \in \Delta_{d_1 -1} \times \cdots \times \Delta_{d_n - 1}$ is a Nash equilibrium for the $\bm{d}$-game $X$ if and only if $p$ is a common zero of the polynomials
\begin{equation}\label{eq NE}
    p_k^{(i)}\big(\pi_i(p) - f^{(i)}_k(p_{-i})\big)
\end{equation}
for all $k \in [d_i]$ and $ i \in [n]$, and $\pi_i(p) - f^{(i)}_k(p_{-i}) \geq 0$ for all $i,k$. 
\end{proposition}

The totally mixed Nash equilibria can therefore be computed as follows:

\begin{corollary}\label{corollary: the difference equations}
The totally mixed Nash equilibria of a $\bm{d}$-game $X$ are the common zeros in $\Delta_{d_1-1}^\circ \times \cdots \times \Delta_{d_n-1}^\circ$ of the $d_1 + \cdots + d_n - n$ multilinear polynomials 
\begin{equation}\label{eq tmNE}
\begin{split}
  \Delta f^{(i)}_{1,k}(p_{-i}) &\coloneqq f^{(i)}_1(p_{-i}) - f^{(i)}_k(p_{-i}) \\
  &\mathrel{\makebox[\widthof{$\coloneqq$}][r]{$=$}} \sum_{\substack{j_l \in [d_l]\\ l \in [n]\setminus\{i\}}}
     \Bigl( X^{(i)}_{j_1 \ldots j_{i-1}\, 1\, j_{i+1} \ldots j_n}
          - X^{(i)}_{j_1 \ldots j_{i-1}\, k\, j_{i+1} \ldots j_n}\Bigr)
     \prod_{l\neq i} p^{(l)}_{j_l}
\end{split}
\end{equation}
   for $k \in [d_i] \setminus \{1\}$ and $ i \in [n]$.
\end{corollary}

The polynomial $\Delta f_{1,k}^{(i)}(p_{-i})$ in \eqref{eq tmNE} is homogeneous of multidegree $\bm{1}_i$, which has $0$ in position $i$ and $1$ everywhere else, so it is naturally seen as a section of the line bundle $\mathcal{O}_{\PP^{\bm d}}(\bm 1_i)$ on multiprojective space $\PP^{\bm{d}}\coloneqq \PP^{d_1-1}_\CC\times \cdots \times \PP_\CC^{d_n-1}$. So the collection of totally mixed Nash equilibria is a subset of the (multi)projective scheme in $\PP^{\bm d}$ defined by these equations.

\begin{definition}
The \emph{Nash equilibrium scheme} of a $\bm{d}$-game $X$ is the subscheme $\ZX \subseteq \PP^{\bm{d}}$ defined by the multihomogeneous ideal generated by the polynomials $\Delta f_{1,k}^{(i)}(p_{-i})$, $i \in [n]$, $k \in [d_i]\setminus\{1\}$.
\end{definition}

It follows that a point $p \in \Delta_{d_1-1}^{\circ}\times \cdots \times \Delta_{d_n-1}^{\circ}$  is a totally mixed Nash equilibrium of a game $X$ if and only if $[p] \coloneqq ([p^{(1)}], \ldots, [p^{(n)}]) \in \PP^{\bm{d}}$ lies in $\ZX$. 
In \autoref{part II} of this paper, we are interested in determining the maximum number of Nash equilibria of generic binary games. If we restrict ourselves to totally mixed Nash equilibria, this question has already been answered in full generality by McKelvey \& McLennan \cite{mckelvey1997maximal} using the BKK theorem \cite[Chapter 6, Theorem 2.8]{gelfand1994discriminants}.
 
\begin{theorem}[McKelvey--McLennan]\label{theorem:mck-mcl}
Consider the $\bigl( \sum_i (d_i-1)\bigr)$-tuple of polytopes
\[
\Delta[d_1, \ldots, d_n] \coloneqq (\Delta^{(1)}, \ldots, \Delta^{(1)}, \Delta^{(2)}, \ldots, \Delta^{(2)}, \ldots, \Delta^{(n)}, \ldots, \Delta^{(n)}),
\]
where each $\Delta^{(i)}\coloneqq \Delta_{d_1 - 1} \times \cdots \times \Delta_{d_{i-1}-1} \times \{0\} \times \Delta_{d_{i+1}-1} \times \cdots \times \Delta_{d_n-1}$ is repeated $d_i - 1$ times. Here we view $\Delta_{d_j -1}$ as a polytope in $\RR^{d_j-1}$ by dropping the first coordinate. The normalised mixed volume of $\Delta[d_1, \ldots, d_n]$ is the maximum number of totally mixed Nash equilibria of a generic $(d_1,\dots,d_n)$-game.

This number coincides with the number $c(d_1,\ldots, d_n)$ of ordered partitions $(B_1, \ldots, B_n)$ of the $(\sum_{i = 1}^n (d_i - 1))$-element set of unknowns $\{p_k^{(i)} : i \in [n],\; k \in [d_i]\setminus \{1\}\}$ such that $\lvert B_i \rvert = d_i - 1$ and $B_i \cap \{p_2^{(i)}, \ldots, p_{d_i}^{(i)}\} = \emptyset$ for all $i \in [n]$.
\end{theorem}
 
\begin{example}
In the binary case, $c(2,\ldots,2)$ ($n$ times) is the number of \emph{derangements} of an $n$-element set. Using \autoref{theorem:mck-mcl}, one can easily calculate
\[
c(2,2) = 1, \qquad c(2,2,2) = 2, \qquad c(2,2,2,2) = 9, \qquad c(2,3,3) = 4;
\]
these values will be useful later.
\end{example} 

From now on assume $d_1 \leq \dots \leq d_n$ and note that $d_n - 1 > \sum_{i = 1}^{n-1} (d_i - 1)$ implies that the number of partitions as in \autoref{theorem:mck-mcl} is zero. The converse also holds: the count is positive for games where $d_n - 1 \leq \sum_{i = 1}^{n-1} (d_i - 1)$ \cite[Theorem 2.8]{abo2025vector}; we call such formats, and games of such a format, \emph{balanced}.

We return to the structure of the equations $\Delta f_{1,k}^{(i)}(p_{-i})$. The collection of these $d_1 + \cdots + d_n - n$ multilinear polynomials can naturally be regarded as a section $s \in H^0(E)$ of the split vector bundle $E \coloneqq \bigoplus_{i=1}^n\bigoplus_{k=2}^{d_i} \mathcal{O}_{\PP^{\bm d}}(\bm 1_i)$ on $\PP^{\bm{d}}$. So the Nash equilibrium scheme $\ZX$ can alternatively be defined as the zero scheme of $s$, and thus, if $\ZX$ is finite, its degree equals the top Chern class $\int_{\Pd} c_{\mathrm{top}}(E) = c(\bm d)$.
For more details and applications of this point of view, see \cite[Section 3]{abo2025vector}.

In \autoref{part I} of this paper, we are interested in \enquote{special games}, i.e.\ balanced games whose Nash equilibrium scheme \emph{fails} to be reduced of the expected codimension. These games constitute the Nash discriminant variety \cite[Definition 3.2]{abo2025vector}.

\begin{definition}
Let $n \in \ZZ_{\geq 2}$ and let $\bm{d}=(d_1, \ldots, d_n) \in \ZZ_{\geq 2}^n$ be a balanced format. Let $V \coloneqq \CC^{d_1} \otimes \cdots \otimes \CC^{d_n}$, so that $V^{\oplus n}$ is the (complexified) parameter space of games. Let $\mathcal{U} \subseteq \PP (V^{\oplus n})$ be the Zariski open set consisting of the games $[X]$ whose Nash equilibrium schemes are reduced of codimension $\sum_{i=1}^n(d_i - 1)$. We call $\Delta(\bm{d}) \coloneqq \PP (V^{\oplus n}) \setminus \mathcal{U}$ the \emph{Nash discriminant variety} of games of format $\bm{d}$.
\end{definition}

The Nash discriminant variety is usually a hypersurface \cite[Theorem 3.7]{abo2025vector} and irreducible \cite[Corollary 5.10 \& 5.11]{neuhaus2026nashtopes}, more precisely:

\begin{theorem}[Abo--Portakal--Sodomaco,  Neuhaus--Portakal--Sodomaco--Tung]\label{thm:nashdischypersurface}
Let $\bm{d}$ be of balanced format and $n\geq 3$. The Nash discriminant variety $\Delta(\bm d) \subseteq \PP(V^{\oplus n})$ has a component of codimension $1$. $\Delta(\bm d)$ is irreducible if and only if $d_n -1 < \sum_{i=1}^{n-1}(d_i-1)$ ($\bm{d}$ is not of \emph{boundary format}).
\end{theorem}

\begin{remark}\label{remark : cone}
Writing out \eqref{eq NE}, we see that the set of Nash equilibria of a $\bm{d}$-game depends only on the \emph{normalised payoffs} $X^{(i)}_{j_1 \ldots j_{i-1}1j_{i+1}\ldots j_n} - X^{(i)}_{j_1 \ldots j_{i-1}kj_{i+1}\ldots j_n}$ for $i \in [n]$ and $k \in [d_i] \backslash \{1\}$. Even further, the Nash equilibrium scheme $\ZX$ only depends on the corresponding section $s_X \in \PP(H^0(E))$. Therefore, we will mostly be working with the discriminant variety of the vector bundle $E$, defined by
\[
\Delta(E) \coloneqq \PP H^0(E) \setminus \{[s]\in \PP H^0(E) : \mathcal{Z}(s) \text{ is reduced of dimension }0 \},
\]
where $\mathcal{Z}(s)$ is the zero scheme of $s$.
The Nash discriminant variety $\Delta(\bm{d})$ is a cone over $\Delta(E)$; therefore many of their properties, such as irreducibility or degree, are the same. In particular, the singular points of $\Delta(E)$ are precisely the images of the singular points of $\Delta(\bm{d})$, excluding the cone vertex. See \cite[Proposition 2.7, Remark 3.4]{abo2025vector} for details.
\end{remark}
\part{Special games}\label{part I}

\section{Special \texorpdfstring{$(2,3,3)$}{(2,3,3)} games}\label{sec:special233games}

It was proved in \cite{abo2025vector} that $(2,2,2)$-games whose Nash equilibrium scheme is zero-dimensional and non-reduced lie in the smooth locus of the Nash discriminant variety (the singular locus consists of those games with positive-dimensional $\ZX$). In this section, we show that this property does not generalise to arbitrary game formats. We first construct a $(2,3,3)$ game with finite non-reduced Nash equilibrium scheme, and then in the following section show that such games are in the singular locus.

\subsection{Games with non-reduced Nash equilibrium scheme}\label{section singular locus}

Let $\bm{x} = (x_1,x_2) \eqqcolon p^{(1)}$, $\bm{y} = (y_1,y_2, y_3)\eqqcolon p^{(2)}$ and $\bm{z} = (z_1,z_2,z_3)\eqqcolon p^{(3)}$. To simplify calculations, we first choose entries of $X^{(2)}$ and $X^{(3)}$ so that 
\[
\begin{aligned}
\Delta f^{(2)}_{1,2} &= x_1z_2-x_2z_1
&\qquad \Delta f^{(3)}_{1,2} &= x_1y_2-x_2y_1\\
\Delta f^{(2)}_{1,3} &= x_1z_3-x_2z_2
&\qquad \Delta f^{(3)}_{1,3} &= x_1y_3-x_2y_2.
\end{aligned}
\]
Setting entries to 0 and 1, one can for example choose
\[
X^{(2)} = \begin{bmatrix}[ccc|ccc|ccc]
    0 & 0 & 0 & 1 & 0 & 1 & 1 & 1 & 0 \\
    0 & 1 & 0 & 0 & 0 & 1 & 0 & 0 & 0
\end{bmatrix}, \qquad X^{(3)} = \begin{bmatrix}[ccc|ccc|ccc]
    0 & 1 & 1 & 0 & 0 & 1 & 0 & 1 & 0 \\
    0 & 0 & 0 & 1 & 0 & 0 & 0 & 1 & 0
\end{bmatrix}, \]
where rows, columns and blocks are indexed by strategies of players 1, 2, and 3, respectively. 
We then choose $X^{(1)}$ such that $\ZX$ consists of two points of multiplicity two.
The Nash equilibrium scheme is defined by the following five polynomials
\[
\Delta f^{(1)}_{1,2} = 
\sum_{1 \leq j,k \leq 3}c_{jk}y_jz_k, \quad  
\Delta f^{(2)}_{1,2}, \quad \Delta f^{(3)}_{1,2}, \quad \Delta f^{(2)}_{1,3},  \quad \Delta f^{(3)}_{1,3},
\]
where $c_{11} = X^{(1)}_{111}-X^{(1)}_{211}, \ldots, c_{33}  = X^{(1)}_{133} - X^{(1)}_{233} $ are the normalised payoffs of player 1.

The last four equations state that each of $(y_1,y_2),(y_2,y_3),(z_1,z_2),(z_2,z_3)$ are proportional to $\bm{x}$. This holds if and only if  $\bm{x} = [a: b]$ and $\bm{y} = \bm{z} = [a^2: ab : b^2] $ for some $[a:b]\in \PP^1$. We now want to choose $c_{11},\ldots, c_{33}$ such that plugging in $\bm{y} = [a^2: ab : b^2]$, $\bm{z} = [a^2: ab : b^2]$ into $\Delta f^{(1)}_{1,2}$ gives a binary form with two double roots, say $(a - b)^2(2a - b)^2$. 

\begin{example}\label{exa:twoDoublePts}
This is achieved by $c_{11} = 4, c_{12} = -6, c_{21} = -6, c_{22} = 13, c_{23} = -3, c_{32} = -3, c_{33} = 1$ and all other coefficients equal to zero.
One possible payoff tensor $X^{(1)}$ which gives these values is the following:
\[X^{(1)} = \begin{bmatrix}[ccc|ccc|ccc]
    4 & 0 & 0 & 0 & 13 & 0 & 0 & 0 & 1 \\
    0 & 6 & 0 & 6 &  0 & 3 & 0 & 3 & 0
\end{bmatrix}. \]
With this choice, $\ZX$ consists of two double points 
\[
\textstyle P_1 = \left(
\left[\frac{1}{2}:\frac{1}{2}\right],
\left[\frac{1}{3}:\frac{1}{3}:\frac{1}{3}\right],
\left[\frac{1}{3}:\frac{1}{3}:\frac{1}{3}\right]
\right),
\qquad
P_2 = \left(
\left[\frac{1}{3}:\frac{2}{3}\right],
\left[\frac{1}{7}:\frac{2}{7}:\frac{4}{7}\right],
\left[\frac{1}{7}:\frac{2}{7}:\frac{4}{7}\right]
\right).
\]

Both double points lie in the relative interior of the product of probability simplices and are therefore totally mixed Nash equilibria.

We know that the point $P_1$ is a double point by computing the local ring of $\ZX$ at $P_1$. In the affine chart $ x_1 = y_1 = z_1 = 1$ with $t = x_2$ this local ring is isomorphic to
\[
\left(\mathbb{C}[t]\big/\big((1-t)^2(2-t)^2\big)\right)_{(t-1)},
\] and is of dimension 2 as a $\CC$-vector space. The multiplicities of $P_2$ and of the points in the examples below are computed in the same way.
\end{example}

\begin{example}
One can also force the two points to have multiplicities 3 and 1, or to have just one point of multiplicity 4. We choose $c_{11},\ldots, c_{33}$ such that substituting $\bm{y} = [a^2: ab : b^2]$, $\bm{z} = [a^2: ab : b^2]$ into $\Delta f^{(1)}_{1,2}$ gives $(a - b)^3(2a - b)$ in the first case, and $(a - b)^4$ in the second case.
For 
\[X^{(1)} = \begin{bmatrix}[ccc|ccc|ccc]
    2 & 0 & 0 & -7 & 0 & 0 & 9 & -5 & 1 \\
    0 & 0 & 0 &  0 & 0 & 0 & 0 &  0 & 0
\end{bmatrix}, \]
$\ZX$ consists of a multiplicity 3 point, and a reduced point. For
    \[X^{(1)} = \begin{bmatrix}[ccc|ccc|ccc]
    1 & 0 & 0 & -4 & 0 & 0 & 6 & -4 & 1 \\
    0 & 0 & 0 &  0 & 0 & 0 & 0 &  0 & 0
\end{bmatrix}, \]
$\ZX$ is a point of multiplicity 4.
\end{example}

\begin{example}
    This method can also be used to construct a $(2,3,3)$ game with one point of multiplicity two and two points of multiplicity one. We choose coefficients such that $\Delta f^{(1)}_{1,2} = (a-b)^2(a-2b)(a-3b)$.  For example, take 
        \[X^{(1)} = \begin{bmatrix}[ccc|ccc|ccc]
    1 & 0 & 0 & -7 & 0 & 0 & 17 & -17 & 6 \\
    0 & 0 & 0 &  0 & 0 & 0 &  0 &   0 & 0
\end{bmatrix}.\qedhere
\]
\end{example}

\subsection{The singular locus of \texorpdfstring{$\Delta(2,3,3)$}{Δ(2,3,3)}}

We show that a $(2,3,3)$ game whose Nash equilibrium scheme consists of two distinct double points lies in the singular locus of the Nash discriminant variety.
Let $\bm{d} = (2,3,3)$ and let  $\Pd = \PP^1 \times \PP^2 \times \PP^2$ and $s \in H^0(E)$, $E = \Oh(0,1,1) \oplus \Oh(1,0,1)^{\oplus 2} \oplus \Oh(1,1,0)^{\oplus 2}$ be as introduced in \autoref{sec:prelim}. By \autoref{remark : cone} it is enough to prove the statement for the discriminant $\Delta(E)$ of the vector bundle $E$ instead of $\Delta(2,3,3)$. Define 
\[
U \coloneqq \{(p,s) \in \Pd \times \PP H^0(E) : s(p) = 0\}
\]
and let $R \subseteq U$ be the subvariety locally defined by $\det(J_p(s))= 0$. The vanishing of the determinant of the Jacobian is well-defined because $\rk E = \dim \PP^{\bm{d}}$ and $s(p) = 0$. 
Let $\pr_1\colon R \to \PP^{\bm{d}}$ and $\pr_2 \colon R \to \PP H^0( E)$ be the projections. The morphisms $\pr_1$ and $\pr_2$, as maps of projective varieties, are proper  \cite[\href{https://stacks.math.columbia.edu/tag/01W6}{01W6}]{stacks-project}.
\begin{lemma}\label{lemma: pr2R = deltaE}
It holds that $\pr_2(R) = \Delta(E)$.
\end{lemma}
\begin{proof}
We have $\pr_2(R)\subset \Delta(E)$ because $s\in \pr_2(R)$ if and only if there is $p\in \PP^{\bm{d}}$ such that $p\in \mathcal{Z}(s)$ and the Jacobian at $p$ does not have full rank.  The Jacobian does not have full rank at $p$ if and only if either $p$ is a non-reduced point of $\mathcal{Z}(s)$ or part of a higher-dimensional component, which implies that $s \in \Delta(E)$.

For the inclusion $\Delta(E)\subset \pr_2(R)$, let $s\in \Delta(E)$. If $\mathcal{Z}(s)\neq \emptyset$ there is $p\in \mathcal{Z}(s)$ such that  the Jacobian at $p$ does not have full rank, so we only need to treat the case of $\mathcal{Z}(s) = \emptyset$. But every section of $E$ has a zero. To see this, notice that the set of $s \in \PP H^0(E)$ with
$\mathcal{Z}(s) \neq \emptyset$ is the image of $U$ under  $\pr_2'\colon U \to \PP H^0(E)$, hence closed because $\pr_2'$ is also proper. Since $c(2,3,3) = 4 > 0$, it contains a dense open subset for example by \autoref{theorem:mck-mcl}, so it is all of
$\PP H^0(E)$. Therefore $\pr_2(R) = \Delta(E)$.
\end{proof}

\begin{lemma}\label{lem:irreducible}
    $R$ is irreducible. 
\end{lemma}

We first show an auxiliary algebraic lemma.

\begin{lemma}\label{lemma: jacobian}
Let $\CC[J_{ij}]$ be the polynomial ring in the $16$ variables $J_{ij}$ appearing in the matrix below. Then the following polynomial is irreducible in $\CC[J_{ij}]$
 \[
 \det \begin{pmatrix}
        0 & J_{12} & J_{13} & J_{14} & J_{15} \\
        J_{21} & 0 & 0 & J_{24} & J_{25} \\
        J_{31} & 0 & 0 & J_{34} & J_{35} \\
        J_{41} & J_{42} & J_{43} & 0 & 0 \\
        J_{51} & J_{52} & J_{53} & 0 & 0
    \end{pmatrix}.
\]
\end{lemma}
\begin{proof}

Let $J$ be the matrix from the statement of the lemma. We use the following elementary result about polynomial multiplication. Suppose $f = gh \in \CC[x_1,\dots,x_n]$ such that $f$ has degree 1 in $x_i$ and degree 1 in $x_j$, which we denote as $\deg_{x_i}f = \deg_{x_j} f = 1$. Suppose that $\deg_{x_i} g = 1$. 
Suppose also that no monomial occurring in $f$ is divisible by $x_ix_j$. Then $\deg_{x_j} h = 0$ and $\deg_{x_j} g = 1$. We also use the following property of determinants: In each non-zero monomial, there are no two entries from the same row or column.

Let $f = \det J$, and suppose $f = gh$. Observe that $f$ is linear (and non-constant) in each of the non-zero matrix entries. Without loss of generality, let $g$ be linear in $J_{12}$. By applying the elementary result, and the fact that $J_{13}$ shares a row with $J_{12}$, we see that $g$ is linear in $J_{13}$. Propagating through
\[
J_{12}, J_{13}, J_{14}, J_{15}, J_{24}, J_{25}, J_{34}, J_{35}, J_{21}, J_{31}, J_{41}, J_{51}, J_{42}, J_{52}, J_{43}, J_{53}
\]
we see that $g$ must be linear in all such variables and $h$ must be independent of all such variables. Hence $h$ is constant, which implies $\det J$ is irreducible as a polynomial in $\CC[J_{ij}]$.
\end{proof}

\begin{proof}[Proof of \autoref{lem:irreducible}]
Consider $\Pd = \PP^1 \times \PP^2 \times \PP^2$ with coordinates $[p^{(1)}] \coloneqq [p_1^{(1)} : p_2^{(1)}]$ on $\PP^1$, $[p^{(2)}] \coloneqq [p_1^{(2)}:p_2^{(2)}:p_3^{(2)}]$, and $[p^{(3)}] \coloneqq [p_1^{(3)}:p_2^{(3)}:p_3^{(3)}]$.
For notational convenience, we select $p_1^{(1)},p_1^{(2)},p_1^{(3)} \ne 0$, so we work in the corresponding affine chart $\mathbb{A}^5$ of $\PP^{\bm{d}}$ with coordinates
\[
    a_1 = \frac{p_2^{(1)}}{p_1^{(1)}}, \qquad
    a_2 = \frac{p_2^{(2)}}{p_1^{(2)}}, \qquad
    a_3 = \frac{p_3^{(2)}}{p_1^{(2)}}, \qquad
    a_4 = \frac{p_2^{(3)}}{p_1^{(3)}}, \qquad
    a_5 = \frac{p_3^{(3)}}{p_1^{(3)}}.
\]
Write $s = (s_1,s_2,s_3,s_4,s_5)$, where 
  \[
\begin{aligned}
s_1 &= \sum_{j,k \in [3]} \alpha_{jk}\, p^{(2)}_j p^{(3)}_k, \\[4pt]
s_2 &= \sum_{\substack{i \in [2], k \in [3]}} \beta_{ik}\, p^{(1)}_i p^{(3)}_k, \qquad
s_3  = \sum_{\substack{i \in [2], k \in [3]}} \beta'_{ik}\, p^{(1)}_i p^{(3)}_k, \\
s_4 &= \sum_{\substack{i \in [2], j \in [3]}} \gamma_{ij}\, p^{(1)}_i p^{(2)}_j, \qquad
s_5  = \sum_{\substack{i \in [2], j \in [3]}} \gamma'_{ij}\, p^{(1)}_i p^{(2)}_j,
\end{aligned}
\]
by \cite{abo2025vector} the 33 coefficients $\alpha, \beta ,\beta', \gamma$ and $\gamma'$ are coordinates on $H^0(E)$. Dehomogenise the $s_i$ to obtain
    \[
    \begin{aligned}
    F_1 &= \frac{s_1}{p_1^{(2)}p_1^{(3)}} 
        = \alpha_{11}
        + \alpha_{12}a_4
        + \alpha_{13}a_5
        + \alpha_{21}a_2
        + \alpha_{22}a_2a_4
        + \alpha_{23}a_2a_5\\
        &\quad + \alpha_{31}a_3
        + \alpha_{32}a_3a_4
        + \alpha_{33}a_3a_5,\\[6pt]
    F_2 &= \frac{s_2}{p_1^{(1)}p_1^{(3)}}
    = \beta_{11} + \beta_{12}a_4
    + \beta_{13}a_5 + \beta_{21}a_1
    + \beta_{22}a_1a_4 + \beta_{23}a_1a_5,\\[6pt]
    F_3 &= \frac{s_3}{p_1^{(1)}p_1^{(3)}}
    = \beta_{11}' + \beta_{12}'a_4
    + \beta_{13}'a_5 + \beta_{21}'a_1
    + \beta_{22}'a_1a_4 + \beta_{23}'a_1a_5,\\[6pt]
    F_4 &= \frac{s_4}{p_1^{(1)}p_1^{(2)}}
    = \gamma_{11} + \gamma_{12}a_2
    + \gamma_{13}a_3 + \gamma_{21}a_1
    + \gamma_{22}a_1a_2 + \gamma_{23}a_1a_3,\\[6pt]
    F_5 &= \frac{s_5}{p_1^{(1)}p_1^{(2)}}
    = \gamma_{11}' + \gamma_{12}'a_2
    + \gamma_{13}'a_3 + \gamma_{21}'a_1
    + \gamma_{22}'a_1a_2 + \gamma_{23}'a_1a_3.
    \end{aligned}
    \]   
A closed subset of a projective space mapping to a projective variety with irreducible fibres of constant dimension is irreducible \cite[Theorem 11.14]{harris1992algebraic}. Consider the map $\pr_1\colon R \to \PP^{\bm{d}}$. Since $\PP^{\bm{d}}$ is irreducible, it is enough to show that for every $p\in \PP^{\bm{d}}$ the fibre $\pr_1^{-1}(p)\subset R$ is irreducible of the same dimension.
    Since the group $\mathrm{GL}_2\times \mathrm{GL}_3 \times \mathrm{GL}_3$ acts transitively on $\PP^{\bm{d}}$ and preserves $R$, all fibres are isomorphic.
    
    Let $q = ([1:0], [1:0:0], [1:0:0]) \in \Pd$. We would like to show $\pr_1^{-1}(q)$ is irreducible. Imposing the condition $s(q) = 0$ sets $\alpha_{11}= 0$, $\beta_{11} = 0$, $\beta_{11}' = 0$, $\gamma_{11} = 0$, $\gamma_{11}' = 0$ in each of the equations $F_1,\dots,F_5$. 
     Let $J \coloneqq  (\frac{\partial F_i}{\partial a_j}(q))_{i,j \in [5]}$, we show that $\det J$  as a polynomial in $\alpha,\beta, \beta', \gamma$ and $\gamma'$ is irreducible. The Jacobi matrix is
 \[
J=
\begin{pmatrix}
0 & \alpha_{21} & \alpha_{31} & \alpha_{12} & \alpha_{13}\\
\beta_{21} & 0 & 0 & \beta_{12} & \beta_{13}\\
\beta_{21}' & 0 & 0 & \beta_{12}' & \beta_{13}'\\
\gamma_{21} & \gamma_{12} & \gamma_{13} & 0 & 0\\
\gamma_{21}' & \gamma_{12}' & \gamma_{13}' & 0 & 0
\end{pmatrix}.
\]
By \autoref{lemma: jacobian} $\det(J)$ is an irreducible polynomial in $\CC[\alpha_{21}, \ldots, \gamma_{13}']$, hence it is also irreducible in a polynomial ring with more variables. The fibre $\pr_1^{-1}(q)$ is an irreducible hypersurface $\det J = 0$ in the linear space $s(q) = 0$  ($\alpha_{11}=\beta_{11} =\beta_{11}' =\gamma_{11} = \gamma_{11}' = 0$). All fibres are isomorphic, hence irreducible, and we conclude that $R$ is irreducible.
\end{proof}

Next we will show that $R$ is birational to a certain incidence variety. Our main tool is the following proposition \cite[Proposition 1.3.2(b)]{gelfand1994discriminants}.
\begin{proposition} \label{prop:GKZ}
    Let $Y \subseteq \PP^m$ be an irreducible projective variety, and let $Y^\vee$ be its projective dual. Let $W_Y^\circ \subseteq \PP^m \times (\PP^m)^*$ be the set of pairs $(y,H)$ where $y$ is a smooth point of $Y$ and $H$ is a hyperplane tangent to $Y$ at $y$, and let $W_Y$ be the Zariski closure of $W_Y^\circ$. Let $\rho$ be the projection of $\PP^m \times (\PP^m)^*$ onto its second factor. If $Y^\vee$ is a hypersurface, then $\rho\colon W_Y \to Y^\vee$ is birational.
\end{proposition}

We will show that $\Delta(E)$ is the projective dual of a certain projective toric variety. The following matrices $A_1,\ldots, A_5$ are used to define the Cayley matrix $A$:
\begin{gather*}
A_1 = \bordermatrix{
 & 1 & a_4 & a_5 & a_2 & a_2a_4 & a_2a_5 & a_3 & a_3a_4 & a_3a_5 \cr
 & 0 & 0 & 0 & 0 & 0 & 0 & 0 & 0 & 0 \cr
 & 0 & 0 & 0 & 1 & 1 & 1 & 0 & 0 & 0 \cr
 & 0 & 0 & 0 & 0 & 0 & 0 & 1 & 1 & 1 \cr
 & 0 & 1 & 0 & 0 & 1 & 0 & 0 & 1 & 0 \cr
 & 0 & 0 & 1 & 0 & 0 & 1 & 0 & 0 & 1 \cr}\in \ZZ^{5\times 9}, \\[6pt]
A_2 = A_3 = \bordermatrix{
 & 1 & a_4 & a_5 & a_1 & a_1a_4 & a_1a_5 \cr
 & 0 & 0 & 0 & 1 & 1 & 1 \cr
 & 0 & 0 & 0 & 0 & 0 & 0 \cr
 & 0 & 0 & 0 & 0 & 0 & 0 \cr
 & 0 & 1 & 0 & 0 & 1 & 0 \cr
 & 0 & 0 & 1 & 0 & 0 & 1 \cr}\in \ZZ^{5\times 6}, \\[6pt]
A_4 = A_5 = \bordermatrix{
 & 1 & a_2 & a_3 & a_1 & a_1a_2 & a_1a_3 \cr
 & 0 & 0 & 0 & 1 & 1 & 1 \cr
 & 0 & 1 & 0 & 0 & 1 & 0 \cr
 & 0 & 0 & 1 & 0 & 0 & 1 \cr
 & 0 & 0 & 0 & 0 & 0 & 0 \cr
 & 0 & 0 & 0 & 0 & 0 & 0 \cr}\in \ZZ^{5\times 6}.
\end{gather*}
Denoting $\bm 1_m = (1,\dots,1) \in \ZZ^{1\times m}$, the Cayley matrix of $A_1,\dots,A_5$ is the block matrix
\[
A = \begin{pmatrix}[c|c|c|c|c]
\bm 1_9 & \bm 0 & \bm 0 & \bm 0 & \bm 0 \\
\bm 0 & \bm 1_6 & \bm 0 & \bm 0 & \bm 0 \\
\bm 0 & \bm 0 & \bm 1_6 & \bm 0 & \bm 0 \\
\bm 0 & \bm 0 & \bm 0 & \bm 1_6 & \bm 0 \\
\bm 0 & \bm 0 & \bm 0 & \bm 0 & \bm 1_6 \\\hline
A_1 & A_2 & A_3 & A_4 & A_5
\end{pmatrix} \in \ZZ^{10 \times 33}.
\]
The matrix $A$ gives rise to a monomial map $\mu_A: (\mathbb{C}^*)^{10} \to \PP^{32}$ where each monomial corresponds to a term in the polynomials $F_1,\ldots, F_5$ together with new variables $y_1,\ldots,y_5$, that is, $\mu_A(a,y) = [y_1:y_1a_4:y_1a_5:\cdots:y_5a_1a_3]$. The (projective) toric variety associated with matrix $A$ is defined as $X_A\coloneqq \overline{\mu_A((\CC^*)^{10})}$. For a given set of coefficients $s \in \PP H^0(E)$ we denote by $H_s \subset \PP^{32}$ the hyperplane $\sum_{j}c_jz_j = 0$ where $c_j$ are the 33 coefficients of $s$. For more details on the Cayley matrices giving rise to Nash discriminants we refer to \cite{neuhaus2026nashtopes}.

\begin{lemma}\label{lemma: cayley matrix delta E}
    Let $A$ be the Cayley matrix as above and $X_A$ the associated toric variety. Then $\Delta(E) = X_A^\vee$.
\end{lemma}
\begin{proof}
This is a consequence of the Cayley trick, as formulated in \cite{mixeddiscriminants}. 
Explicitly, define $F_1,\dots,F_5, a_1, \dots, a_5$ as in the proof of \autoref{lem:irreducible}, introduce new variables $y_1,\dots,y_5$, and define 
\[\phi_s(a, y) = y_1F_1(a) + \cdots + y_5 F_5(a).\]
 The point $(a,y)\in (\CC^*)^{10}$ is a singular point of the hypersurface $\phi_s(a,y) = 0$ if and only if $\frac{\partial \phi_s}{\partial y_i} = 0$ for each $i$, which means $F_1(a) = \cdots = F_5(a) = 0$, and $\frac{\partial \phi_s}{\partial a} = (\frac{\partial \phi_s}{\partial a_1},\ldots,\frac{\partial \phi_s}{\partial a_5}) = y^TJ_a(s) = 0$. This happens if and only if the hyperplane $H_s \subset \PP^{32}$ is tangent to $X_A$ at $\mu_A(a,y)$. Let $T$ be the set of all $s$ for which such a point $(a,y) \in (\CC^*)^{10}$ exists. As $\mu_A((\CC^*)^{10})$ is a dense open subset of $X_A$ consisting of smooth points, we have $X_A^\vee = \overline{T}$.

Let $R' \subset R$ be the set of all $(a,s)$ with  $a \in (\CC^*)^5$, $\rk J_a(s) = 4$ and such that the left kernel of $J_a(s)$ is spanned by some $y \in (\CC^*)^5$.
Then $R'$ is a non-empty open subset of $R$, because one can take $a=y = (1,1,1,1,1)$ and the values of $F_1,\ldots, F_5$ at $a$ and the derivatives which are not identically 0 can be prescribed freely, so we can pick $s$ satisfying the conditions. 
Thus by \autoref{lem:irreducible} we have $\overline{R'} = R$. Also, since $\pr_2$ is proper, $\overline{\pr_2(R')} = \pr_2(\overline{R'})$. Since $\pr_2(R')\subseteq T \subseteq \pr_2(R)$, we obtain
\[
\Delta(E)  = \pr_2(R) = \overline{\pr_2(R)} \supseteq X_A^\vee = \overline{T} \supseteq \overline{\pr_2(R')} = \pr_2(\overline{R'}) = \pr_2(R) = \Delta(E).\qedhere
\]
\end{proof}

\begin{lemma}\label{lemma: birationality gkz}
    $R$ is birational to the incidence variety $W_{X_A}$ from \autoref{prop:GKZ} with a birational map commuting with the projections to $\PP H^0(E)$.
\end{lemma}

\begin{proof}
Let $W'$ be the non-empty open subset of $W_{X_A}^\circ$ consisting of the pairs $(\mu_A(a,y),H_s)$ such that $(a,y) = (a_1,\dots,a_5,y_1,\dots,y_5)$ is in the complex torus and the section $s$ giving rise to the hyperplane $H_s$ 
is such that  $\rk J_a(s) = 4$. Define a map $\psi\colon R' \to W'$ given by $(a,s) \mapsto (\mu_A(a,y), H_s)$. To see that $\psi$ is well defined, observe that the rank 4 condition on the Jacobian makes $y$ retrievable by linear algebra from the data of $a,s$; in particular, take $y$ which spans $  \ker J_a(s)^T$. Also, every monomial of $\mu_A$ is linear in $y$ so $\mu_A(a,\lambda y) = \lambda \mu_A(a,y)$ and the point $\mu_A(a,y)$ does not depend on the choice of $y$. The map $\psi$ is invertible since we can recover $a$ by ratios of coordinates of the monomial map $\mu_A$, such as $a_2 = \frac{y_1a_2}{y_1}$. Thus $R'$ and $W'$ are isomorphic.
\end{proof}

\begin{theorem}\label{thm:233-double-point}
    A $(2,3,3)$ game whose Nash equilibrium scheme consists of two distinct double points lies in the singular locus of the Nash discriminant variety.
\end{theorem}
\begin{proof}

By \autoref{thm:nashdischypersurface} and \autoref{remark : cone}, $\Delta(E)$ is a hypersurface. Since $X_A^\vee = \Delta(E)$ by \autoref{lemma: cayley matrix delta E}, \autoref{prop:GKZ} shows that $\rho \colon W_{X_A} \to \Delta(E)$ is birational. By \autoref{lemma: birationality gkz}, it follows that $\pr_2 = \rho \circ \psi \colon R \to \Delta(E)$ is birational as well.

Let $\Delta(E)_{\text{reg}}$ be the smooth locus of $\Delta(E)$. Assume there is a section $s \in \Delta(E)_{\text{reg}}$ such that $\mathcal{Z}(s) \subseteq \PP^{\bm{d}}$ is finite consisting of two double points. Let $S \subseteq \Delta(E)_{\text{reg}}$ be an open neighbourhood of $s$ such that $\pr_2 \colon \pr_2^{-1}(S) \to S$ is finite; this is possible by \cite[\href{https://stacks.math.columbia.edu/tag/02OH}{02OH}]{stacks-project} because $\pr_2$ is proper and $\pr_2^{-1}(s)$ is finite. Then by Zariski's Main Theorem \cite[Chapter III, Section 9]{mumford1999redbook} 
$\pr_2$ is an isomorphism on $\pr_2^{-1}(S)$, which is absurd since $s$ has two preimages.
\end{proof}
Applying \autoref{thm:233-double-point} and \autoref{remark : cone} to the example from the previous section, we obtain:
\begin{corollary}
The game from \autoref{exa:twoDoublePts} with Nash equilibrium scheme consisting of two double points is in the singular locus of $\Delta(2,3,3)$ although the scheme is finite.
\end{corollary}

\part{Maximum number of Nash equilibria for binary games}\label{part II}

The goal of this second part is to answer the following question: what is the maximum number of Nash equilibria for generic 4-player binary games? We first explain what we mean by the word generic. Fix a format $\bm{d} = (d_1, \ldots, d_n)$ and let $k \coloneqq d_1\dotsm d_n$. For a property $P$, let $\mathcal{S}(P)$ be the set of all games $X = (X^{(1)}, \ldots, X^{(n)}) \in (\RR^k)^{n}$ for which $P$ is false. We say that $P$ holds for all generic $\bm{d}$-games (or games with property $P$ are generic) if $\mathcal{S}(P)$ is a set of measure zero.
Similarly, we say that games with property $P$ are non-generic if the set of all games with property $P$ has measure zero.
The properties we will consider are semi-algebraic in nature, so they will hold in an open subset of $(\RR^k)^{n}$.

We define $\mu(n)$ to be the largest natural number $l$ such that the set of games which have exactly $l$ Nash equilibria has positive measure. It is known that $\mu(n)$ is finite \cite[Section 5]{vidunas2017counting}.
As mentioned in the introduction, this number is known for 2-player binary games ($\mu(2) = 3$) and 3-player binary games ($\mu(3) =9$). In the following sections we establish that $\mu(4) = 45$. The main ingredient of the proof is a bound on the maximal equilibrium configurations of generic 3-player binary games (\autoref{lemma: upper bounds nash config}), together with the maximum number of totally mixed Nash equilibria of generic binary games. In \cite{jahani2024advanced}, $\mu(3) =9$ is proved using the concept of equilibrium index. Before studying 4-player binary games, we present a proof of the 3-player case (\autoref{max nr NE 3 player}) which does not rely on the use of index theory. 

\section{3-player binary games}\label{sec:3player}

\subsection{Proof of \texorpdfstring{$\mu(3)=9$}{μ(3)=9}}\label{sec:proofMu3=9}

We follow the notation, and in part also the proofs, of \cite[Chapter 2]{jahani2024advanced}. Given the payoff tensors $(X^{(1)},X^{(2)},X^{(3)})$, the set of Nash equilibria depends only on the  normalised payoffs $X^{(1)}_{1jk}-X^{(1)}_{2jk}$, $X^{(2)}_{i1k}-X^{(2)}_{i2k}$ and $X^{(3)}_{ij1}-X^{(3)}_{ij2}$ for $i,j,k \in [2]$. So we can without loss of generality use the payoff tensors of the following form,
\[
    X^{(1)} = \begin{bmatrix}[cc|cc]
      0 &   0 &   0 &   0 \\
    A_1 & A_2 & A_3 & A_4
\end{bmatrix}, \qquad 
X^{(2)} = \begin{bmatrix}[cc|cc]
    0 & B_1 & 0 & B_2 \\
    0 & B_3 & 0 & B_4
\end{bmatrix}, \qquad
X^{(3)} = \begin{bmatrix}[cc|cc]
    0 & 0 & C_1 & C_3 \\
    0 & 0 & C_2 & C_4
\end{bmatrix}.
\]
$A_1, \ldots, C_4$ are the \emph{negatives} of the normalised payoffs of \autoref{remark : cone}; by abuse of language we also call them normalised payoffs. Let $x_1,x_2,x_3$ be the probabilities that player 1, 2 and 3 choose their \emph{second} strategy, and $\bar{x}_i \coloneqq 1-x_i$ the probability of choosing the first. 
Then we can represent the set of mixed strategy tuples by the 3-dimensional cube $[0,1]^3$. For each player, its expected payoff given it plays its second strategy is as follows:
\begin{align*}
    \text{Player 1:}\qquad \sigma_1(x_2,x_3) &= \bar{x}_2\bar{x}_3A_1 + x_2\bar{x}_3A_2 + \bar{x}_2x_3A_3 + x_2x_3A_4,\\
    \text{Player 2:}\qquad \sigma_2(x_3,x_1) &= \bar{x}_3\bar{x}_1B_1 + x_3\bar{x}_1B_2 + \bar{x}_3x_1B_3 + x_3x_1B_4,\\
    \text{Player 3:}\qquad \sigma_3(x_1,x_2) &= \bar{x}_1\bar{x}_2C_1 + x_1\bar{x}_2C_2 + \bar{x}_1x_2 C_3 + x_1x_2C_4.
\end{align*}
By normalisation, the expected payoff of a player given that it plays its first strategy is $0$, therefore we have
\begin{align*}
    \pi_1(x_1,x_2,x_3) & = x_1 \sigma_1(x_2,x_3),\\
    \pi_2(x_1,x_2,x_3) & = x_2 \sigma_2(x_3,x_1),\\
    \pi_3(x_1,x_2,x_3) & = x_3 \sigma_3(x_1,x_2).
\end{align*}
The best responses of player 1 to $(x_2,x_3)$, i.e.\ the values $x_1$ that maximise $\pi_1(x_1,x_2,x_3)$, are 
\[
     \begin{cases}
       x_1 = 0 &\text{ if }\sigma_1(x_2,x_3) < 0, \\
    x_1 \in [0,1]   &\text{ if }\sigma_1(x_2,x_3) = 0, \\
    x_1 = 1  &\text{ if }\sigma_1(x_2,x_3) > 0.
    \end{cases} 
\]
Similarly, we can determine the best responses for players 2 and 3.

We will show that $\mu(3) = 9$ by reducing the problem to subgames. For example, if $X$ is a $(2,2,2)$ game and $(0,x_2,x_3)$ is a Nash equilibrium of $X$, then $(x_2,x_3)$ must be a Nash equilibrium of the subgame where player 1 is fixed to choose strategy 1, i.e.\ the binary game with players $\{2,3\}$ and payoff tensors
\begin{align*}
   X_{\mathrm{sub}}^{(2)} = \begin{bmatrix}
        0 & 0 \\
        B_1 & B_2 \\
    \end{bmatrix}, \qquad 
      X_{\mathrm{sub}}^{(3)} =  \begin{bmatrix}
        0 & C_1 \\
        0 & C_3 \\
    \end{bmatrix}.
\end{align*}
\begin{remark}
The converse is false: if $(x_2,x_3)$ is a Nash equilibrium of the above subgame, $(0,x_2,x_3)$ need not be a Nash equilibrium of $X$ since we also need $\sigma_1(x_2,x_3)\leq 0$. This semi-algebraic condition makes the search for the maximum number of Nash equilibria for a generic game surprisingly subtle even though the totally mixed case is relatively well-understood \cite{mckelvey1997maximal}.
\end{remark}
To generalise this approach to more players, we introduce some notation. For an $n$-player binary game $X$, let $\mathcal{N}$ denote the set of Nash equilibria and $\mathcal{F}_i$ the union of the relative interiors of all faces of the cube $[0,1]^n$ of dimension $i$. Let $n_i \coloneqq  \lvert \mathcal{N} \cap \mathcal{F}_i \rvert$; we first bound each $n_i$ separately before considering their interaction.

\begin{lemma}\label{separatebound222}
    For generic 3-player binary games, we have $n_3 \leq 2$, $n_2 \leq 6$, $n_1 = 0$ and $n_0 \leq 4$.
    Hence a generic 3-player binary game has at most 12 Nash equilibria.
\end{lemma}
\begin{proof}
We prove each bound separately. 
\begin{enumerate}[wide]
\item \underline{$n_3 \leq 2$}: We follow the proof in \cite[Section 1.1.5]{jahani2024advanced}. For a totally mixed Nash equilibrium, we need the best responses of all three players to be in $(0,1)$. So by the discussion above, $\sigma_1(x_2,x_3) = \sigma_2(x_3,x_1) = \sigma_3(x_1,x_2) = 0$, which gives
\begin{align}
    & A_1 + A'_2x_2 + (A'_3 + A'_4x_2)x_3 = 0, \label{n0boundeq1}\\
    & B_1 + B'_3x_1 + (B'_2 + B'_4x_1)x_3 = 0, \label{n0boundeq2}\\
    & C_1 + C'_2 x_1 + (C'_3 + C'_4 x_1)x_2 = 0, \label{n0boundeq3}
\end{align}
where $A'_2 = A_2-A_1$, $A'_3=A_3-A_1$, $A'_4 = A_1-A_2-A_3+A_4$ and so on. 
We can eliminate $x_3$ from the first two equations by multiplying \eqref{n0boundeq1} by $(B'_2+B'_4x_1)$ and \eqref{n0boundeq2} by $(A'_3+A'_4x_2)$. Eliminating $x_3$ and expanding gives
\begin{align}\label{n0boundeq4}
    (A_1B'_2-A'_3B_1) + (A_1B'_4 - A'_3B'_3)x_1 + (A'_2B'_2 - A'_4B_1 + (A'_2B'_4 - A'_4B'_3)x_1)x_2 = 0.
\end{align}
Now we can eliminate $x_2$ from equations \eqref{n0boundeq3} and \eqref{n0boundeq4} by multiplying the former by $(A'_2B'_2 - A'_4B_1 + (A'_2B'_4 - A'_4B'_3)x_1)$ and the latter by $(C'_3 + C'_4 x_1)$. We obtain the following quadratic equation in $x_1$
\begin{align}\label{n0boundeq5}
    \begin{vmatrix}
        A_1 & A'_3 & C'_2 \\
        A'_2 & A'_4 & C'_4 \\
        B'_3 & B'_4 & 0 
    \end{vmatrix}x_1^2 + \Bigg(\begin{vmatrix}
        A_1 & A'_3 & C_1 \\
        A'_2 & A'_4 & C'_3 \\
        B'_3 & B'_4 & 0 
    \end{vmatrix} + \begin{vmatrix}
        A_1 & A'_3 & C'_2 \\
        A'_2 & A'_4 & C'_4 \\
        B_1 & B'_2 & 0 
    \end{vmatrix}\Bigg) x_1 + \begin{vmatrix}
        A_1 & A'_3 & C_1 \\
        A'_2 & A'_4 & C'_3 \\
        B_1 & B'_2 & 0 
    \end{vmatrix} = 0.
\end{align}
The games where the coefficient of $x_1^2$ is zero are of measure zero, because the coefficient is a non-zero polynomial in the payoffs. Thus these games are non-generic. Hence there are at most two solutions for $x_1$. If we additionally assume $B'_2 + B'_4 x_1 \neq 0$ and $C'_3 + C'_4 x_1 \neq 0$ 
(noting the games where equality holds are non-generic), equations \eqref{n0boundeq2} and \eqref{n0boundeq3} give at most one solution $(x_2,x_3)$ for every $x_1$, therefore $n_3 \leq 2$.
\item \underline{$n_2 \leq 6$}: As $n_2$ counts the number of Nash equilibria of a game $X$ in the relative interior of each of the six facets, these are Nash equilibria of subgames of $X$ where we fix one player to have a pure strategy. For generic games, we can also assume the subgames to be generic. So it suffices to show that generic 2-player binary games have at most one totally mixed Nash equilibrium. This is easy to see, as the equations \eqref{eq tmNE} in \autoref{corollary: the difference equations} form a system of two linear equations in two variables, which generically has at most one solution.
\item \underline{$n_1 = 0$}: Suppose a game $X$ has a Nash equilibrium in the interior of the edge $x_2 = 0, x_3 = 0$. As we must have $\sigma_1(x_2,x_3) = 0$, it follows that $A_1 = 0$, so these games are non-generic. Similarly, we can conclude that generic games do not have Nash equilibria on the interior of any edge.
\item \underline{$n_0 \leq 4$}: We follow the proof of Lemma 2.1 in \cite{jahani2024advanced}. If $n_0 > 4$, then there is an edge which has both of its vertices as Nash equilibria. These are both pure Nash equilibria. Without loss of generality, they are on the edge $x_1 = x_2 = 1$. So $v_1 \coloneqq (1,1,0)$ and $v_2 \coloneqq (1,1,1)$ are pure Nash equilibria. This implies the following: 
\begin{align*}
    v_1 \text{ is an NE: }& \sigma_3(1,1) \leq 0 \\
    v_2 \text{ is an NE: }& \sigma_3(1,1) \geq 0.
\end{align*}
Hence, we have $\sigma_3(1,1) = C_4 = 0$, so these games are non-generic.\qedhere
\end{enumerate}
\end{proof}

A useful tool in determining the possible numbers of Nash equilibria of generic games is the following result of Wilson \cite{wilson1971computing}; see also \cite{Harsanyi1973Oddness}.
\begin{theorem}
The total number of Nash equilibria in a generic game is odd.
\end{theorem}
So to show that the number of Nash equilibria for generic 3-player binary games is at most 9, it suffices to show that no such game has 11 Nash equilibria. So we need to exclude the following cases
\begin{align*}
    (n_0, n_2, n_3) \in \{(4,5,2),\;(3,6,2),\; (4,6,1)\}.
\end{align*}
We will exclude the first case in \autoref{lemma: opposite} and the last two cases in \autoref{lemma: 6 pmNE not generic}. We first prove the preliminary \autoref{lemma: conditions pmNE candidates} and \autoref{lemma: 5 or 6 pmne implies 0 4 pure}. We use the following definition, adapting \autoref{def:NEprelim} in the case of generic games.

\begin{definition}
Let $\mathcal{N}$ be the set of Nash equilibria of a 3-player binary game.
\begin{enumerate}
    \item A \emph{pmNE} is a Nash equilibrium in $\mathcal{N} \cap \mathcal{F}_2$, for generic games; these are the same as partially mixed Nash equilibria because of \autoref{separatebound222}.
    \item A \emph{tmNE} refers to a Nash equilibrium in $\mathcal{N} \cap \mathcal{F}_3$,
    \item A \emph{pmNE candidate} is a point lying in the relative interior of a facet $F$ of $[0,1]^3$ that is a totally mixed Nash equilibrium in the $(2,2)$ subgame obtained by fixing the choice of the player corresponding to $F$, i.e.\ the player whose coordinate is constant on $F$.
\end{enumerate}
\end{definition}

\begin{lemma}\label{lemma: conditions pmNE candidates}
    For generic $(2,2,2)$ games, a facet of $[0,1]^3$ contains a pmNE candidate  if and only if the corresponding condition holds:
    \begin{align*}
        \text{for the facet $x_3 = 0$}: & \quad \sgn A_1 \neq \sgn A_2, \quad \sgn B_1 \neq \sgn B_3, \\
         \text{for the facet $x_3 = 1$}: & \quad \sgn A_3 \neq \sgn A_4, \quad \sgn B_2 \neq \sgn B_4, \\
        \text{for the facet $x_2 = 0$}: & \quad  \sgn A_1 \neq \sgn A_3, \quad \sgn C_1 \neq \sgn C_2,  \\
        \text{for the facet $x_2 = 1$}: & \quad  \sgn A_2 \neq \sgn A_4, \quad \sgn C_3 \neq \sgn C_4, \\
        \text{for the facet $x_1 = 0$}: & \quad \sgn B_1 \neq \sgn B_2, \quad  \sgn C_1 \neq \sgn C_3, \\
        \text{for the facet $x_1 = 1$}: & \quad \sgn B_3 \neq \sgn B_4, \quad \sgn C_2 \neq \sgn C_4.
    \end{align*}
\end{lemma}
\begin{proof}
    We show the facet $x_1 = 0$ has a pmNE candidate if and only if $\sgn B_1 \neq \sgn B_2$ and $\sgn C_1 \neq \sgn C_3$; the reasoning for the other facets is analogous. If $(0,x_{2},x_{3})$ is a pmNE candidate for $x_{2},x_{3} \in (0,1)$, we get that $\sigma_2(x_3,0) = (1-x_3)B_1+x_3B_2$ and $\sigma_3(0,x_2) = (1-x_2)C_1 +x_2C_3$ both have roots in $(0,1)$, therefore $\sgn B_1 \neq \sgn  B_2$ and $\sgn C_1 \neq \sgn C_3$ (remember that all normalised payoffs $A_1,A_2,\ldots, C_3, C_4$ are assumed to be non-zero in the generic setup). Conversely, if $\sgn B_1 \neq \sgn B_2 $ and $\sgn C_1 \neq \sgn C_3$ then the facet $x_1 = 0$ has a pmNE candidate, whose coordinates are the roots of $\sigma_2(x_3,0)$ and $\sigma_3(0,x_2)$. 
\end{proof}

\begin{lemma}\label{lemma: 5 or 6 pmne implies 0 4 pure}
If a generic 3-player binary game has 5 or 6 pmNE candidates, it has 0 or 4 pure Nash equilibria.
\end{lemma}

The following simple argument was found with the assistance of AI after initially reviewing the proof in \cite{jahani2024advanced}.

\begin{proof}
We reduce the case of 5 pmNE candidates to the case of 6 pmNE candidates. 
Without loss of generality, assume that every facet has a pmNE candidate except possibly $x_1 = 1$. By \autoref{lemma: conditions pmNE candidates}, this gives us the following conditions 
\begin{align*}
        x_3 = 0\colon \quad &\sgn A_1 \neq \sgn A_2 \quad \sgn B_1 \neq \sgn B_3 \\
        x_3 = 1\colon \quad &\sgn A_3 \neq \sgn A_4 \quad \sgn B_2 \neq \sgn B_4 \\
        x_2 = 0\colon \quad & \sgn A_1 \neq \sgn A_3 \quad \sgn C_1 \neq \sgn C_2  \\
         x_2 = 1\colon \quad & \sgn A_2 \neq \sgn A_4 \quad \sgn C_3 \neq \sgn C_4 \\
         x_1 = 0\colon \quad & \sgn B_1 \neq \sgn B_2 \quad \sgn C_1 \neq \sgn C_3.
\end{align*}

The above inequalities also force $\sgn B_3 \neq \sgn B_4$ and $\sgn C_2 \neq \sgn C_4$, so we do have all $6$ pmNE candidates.

Fixing a choice of $(\sgn A_1, \sgn B_1, \sgn C_1)\in \{-1,1\}^3$ determines the signs of all of the normalised payoffs. To test whether a vertex $v = (v_1,v_2,v_3)$ of $[0,1]^3$ is a pure Nash equilibrium we need $(2v_i-1)\sigma_i(v_{i+1},v_{i+2})>0$ for all $i\in [3]$. Here the indices are to be read modulo 3. But $\sigma_i(v_{i+1},v_{i+2})$ is the expected payoff given player $i$ plays its second strategy. This means that for every $i\in [3]$ we compare the payoff of player $i$ at $v$ with its payoff after flipping $v_i$ from 0 to 1 and vice versa; the difference is $\pm \sigma_i(v_{i+1},v_{i+2})$. That way we can orient the edges of the cube. Consider the first example in \autoref{fig:cubes-all}, where the vertex labels are the payoff vectors. There is an edge from $(0,0,0)$ to $(A_1,0,0)$ because $A_1>0$, so player 1, whose coordinate changes, increases its payoff. Similarly, there is an edge from $(A_2,B_3,0)$ to $(A_4,B_4, C_4)$, because $C_4 >0$.

\begin{figure}
\centering
\renewcommand{\cubescale}{0.74} 
\def\arr#1#2#3#4{\if#2+\draw[#1] (#3) -- (#4);\else\draw[#1] (#4) -- (#3);\fi}
\def\signcube#1#2#3#4#5{%
\cubecoords
\foreach \v in {#5} {\expandafter\gdef\csname ne@\v\endcsname{}}%
\arr{edge}{#2}{O}{A}  \arr{hidden, arrowpos=0.3}{#2}{B}{a}
\arr{edge, arrowpos=0.3}{#2}{C}{al}  \arr{edge}{#2}{b}{D}
\arr{hidden}{#3}{O}{a}  \arr{edge}{#3}{B}{A}  \arr{edge}{#3}{b}{al}  \arr{edge}{#3}{C}{D}
\arr{edge}{#4}{O}{al}  \arr{edge}{#4}{C}{A}  \arr{hidden}{#4}{b}{a}  \arr{edge}{#4}{B}{D}
\cubevertices{(#1)\quad $\operatorname{sgn}(A_1,B_1,C_1)=(#2,#3,#4)$}
\foreach \v in {#5} {\expandafter\global\expandafter\let\csname ne@\v\endcsname\relax}}
\begin{tikzpicture}[cube, lab/.style={font=\scriptsize}]
\begin{scope}                                 \signcube{a}{+}{+}{+}{A,a,al,D}  \end{scope}
\begin{scope}[xshift=10.4cm]                  \signcube{b}{+}{+}{-}{}          \end{scope}
\begin{scope}[yshift=-7.2cm]                  \signcube{c}{+}{-}{+}{}          \end{scope}
\begin{scope}[xshift=10.4cm, yshift=-7.2cm]   \signcube{d}{+}{-}{-}{}          \end{scope}
\begin{scope}[yshift=-14.4cm]                 \signcube{e}{-}{+}{+}{}          \end{scope}
\begin{scope}[xshift=10.4cm, yshift=-14.4cm]  \signcube{f}{-}{+}{-}{}          \end{scope}
\begin{scope}[yshift=-21.6cm]                 \signcube{g}{-}{-}{+}{}          \end{scope}
\begin{scope}[xshift=10.4cm, yshift=-21.6cm]  \signcube{h}{-}{-}{-}{O,B,C,b}   \end{scope}
\end{tikzpicture}
\caption{ Orientation of the cube edges in all eight choices of $(\operatorname{sgn}A_1,\operatorname{sgn}B_1,\operatorname{sgn}C_1)$. Red vertices are pure Nash equilibria (sinks). The vertex labels are the payoff vectors. An edge in direction $i$ points towards the endpoint where player $i$ receives the higher payoff.}
\label{fig:cubes-all}
\end{figure}
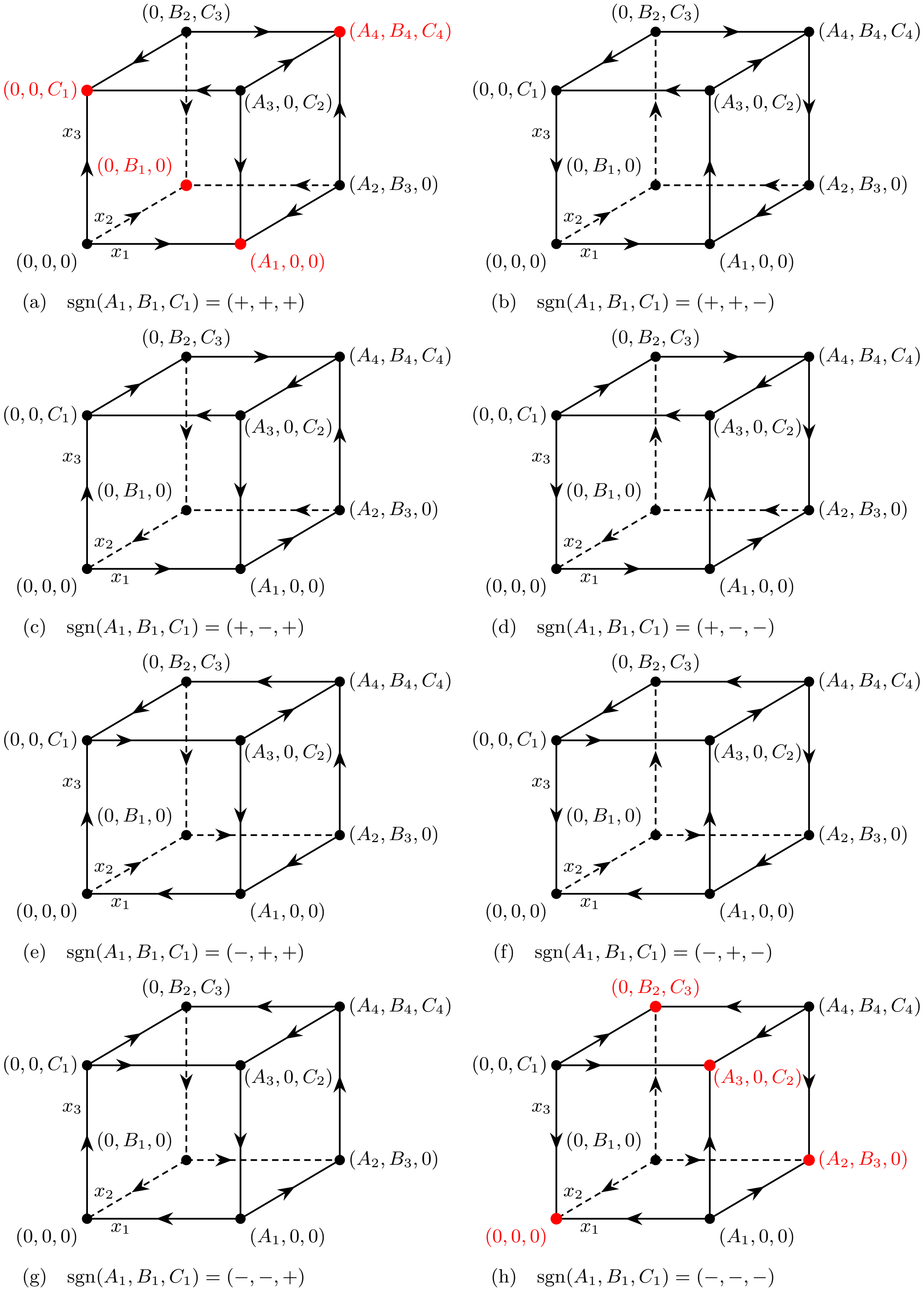

All 8 possibilities of $(2v_i-1)\sigma_i(v_{i+1},v_{i+2})>0$ are displayed in \autoref{fig:cubes-all}. We see that in two of them we have 4 pure Nash equilibria, while in the other six we have 0.
\end{proof}

In \autoref{lemma: opposite} and \autoref{lemma: 6 pmNE not generic}, we show that $|\mathcal{N}\cap \mathcal{F}_2|+|\mathcal{N}\cap \mathcal{F}_3|\leq 6$ for generic $(2,2,2)$ games. In \autoref{refute hertling}, we will give an example of a game with 4 pmNE and two tmNE and show that the games which attain the upper bound of 6 have positive measure.

\begin{lemma}\label{lemma: opposite}
Let $X$ be a generic $(2,2,2)$-game with a pmNE on each of the facets $x_3=0$ and $x_3=1$. If $\sgn A_1\neq\sgn A_3$ and $\sgn B_1\neq\sgn B_2$, then $X$ has at most one tmNE. The analogous statements hold after permuting the players. In particular, if a generic $(2,2,2)$-game has at least 4 pmNE, then it has at most one tmNE, except possibly in the case when there are exactly 4 pmNE on two pairs of opposite facets.
\end{lemma}

\begin{proof}
We first deduce the second statement from the first; so suppose that $X$
has at least 4 pmNE. Then two of them lie on a pair of opposite facets and
a third on a further facet, so without loss of generality the facets given
by $x_3=0$, $x_3=1$, $x_2=0$ have a pmNE. For the fourth pmNE there are two possibilities. Either there is a pmNE on the facet $x_1=0$ or on the facet $x_1=1$, so that there is only one pair of Nash equilibria on opposite facets in total (on $x_3 = 0$ and $x_3 = 1$). We call this `Case I'. If we have 5 or 6 pmNE then we can find a configuration of 4 pmNE satisfying the conditions of Case I. In the other case, there is a pmNE on the facet $x_2=1$ giving us pmNE on two pairs of opposite facets. We call this `Case II'. In \autoref{lemma: 1 4 2}, we give an example of such a game with two tmNE and show that the set of such games has positive measure. In Case I we may assume, after possibly exchanging the two strategies of
player 1, that the fourth pmNE lies on the facet $x_1=0$. Then the pmNE on
$x_2=0$ and $x_1=0$ give $\sgn A_1\neq\sgn A_3$ and $\sgn B_1\neq\sgn B_2$
by \autoref{lemma: conditions pmNE candidates}, so the second statement
follows from the first.

It remains to prove the first statement. So assume that there are pmNE on
the facets $x_3=0$ and $x_3=1$, and that $\sgn A_1\neq\sgn A_3$ and
$\sgn B_1\neq\sgn B_2$.
For $(x_{1}',x_{2}',0)$ and $(x_{1}'',x_{2}'',1)$ to be pmNE we need $\sigma_1(x_{2}',0) = \sigma_1(x_{2}'',1) = \sigma_2(0,x_{1}') = \sigma_2(1,x_{1}'') =0$. Additionally we need $\sigma_3(x_{1}',x_{2}')$ and $\sigma_3(x_{1}'',x_{2}'')$ to have opposite signs. For any tmNE $(x_1''',x_2''',x_3''')$ we need $\sigma_1(x_2''',x_3''') = \sigma_2(x_3''',x_1''') =0.$ Therefore partially mixed Nash equilibria of the form $(x_{1}',x_{2}',0)$, $(x_{1}'',x_{2}'',1)$ and all tmNE lie on the intersection of the surfaces $\sigma_1 = 0$ and $\sigma_2 = 0$, so let us compute it.

From $\sigma_1(x_2,x_3) = 0$ we isolate $x_2$ and get $x_2 = -\frac{A_1+A'_3x_3}{A'_2+A'_4x_3}$, analogously from $\sigma_2(x_3,x_1) = 0$ we get $ x_1  = -\frac{B_1+B'_2x_3}{B'_3+B'_4x_3}$, let us insert this into $\sigma_3(x_1,x_2)$. We get for all points of the zero sets of $\sigma_1(x_2,x_3)$ and $\sigma_2(x_3,x_1)$ the following expression

\begin{align*}
    f(x_3)& \coloneqq\sigma_3(x_1(x_3), x_2(x_3)) \\
    &\mathrel{\makebox[\widthof{$\coloneqq$}][r]{$=$}} C_1 - C'_2\frac{B_1+B'_2x_3}{B'_3+B'_4x_3} - C'_3 \frac{A_1+A'_3x_3}{A'_2+A'_4x_3} + C'_4 \!\left(\frac{B_1+B'_2x_3}{B'_3+B'_4x_3} \right)\!\left(\frac{A_1+A'_3x_3}{A'_2+A'_4x_3} \right).
\end{align*}
Generically, the denominators appearing in the definition of $f$ do not vanish at the Nash equilibria. For the tmNE, by defining an equation in $x_3$ analogous to Equation \eqref{n0boundeq5}, we may assume that any of its two solutions $x_3'$ and $x_3''$ satisfy $B'_3+B'_4x_3\neq 0$, $A'_2+A'_4x_3\neq 0$. Likewise, we can assume that $0$ and $1$ are not roots of $B'_3+B'_4x_3$ and $A'_2+A'_4x_3$. Finally, assume for the remainder of the proof that $\frac{B_1}{B'_2}\neq \frac{B'_3}{B'_4}$ and $\frac{A_1}{A'_3}\neq \frac{A'_2}{A'_4}$ so poles and roots of the rational functions do not cancel.

Existence of pmNE on the facets $x_3=0$ and $x_3 = 1$ implies that $f(0)$ and $f(1)$ have opposite sign. We exclude the case that either of them is $0$ (this is a generic condition). For a tmNE $(x_1',x_2',x_3')$ it holds that $f(x_3') = 0$ and any $x_3'' \in (0,1)$ such that $f(x_3'') = 0$ gives rise to a unique tmNE if $0<-\frac{B_1+B'_2x_3''}{B'_3+B'_4x_3''}<1 $ and $0<-\frac{A_1+A'_3x_3''}{A'_2+A'_4x_3''}<1$. 

After clearing the denominators we get a quadratic function
\begin{equation}
\begin{split}
g(x_3)&\coloneqq (B'_3+B'_4x_3)(A'_2+A'_4x_3)f(x_3)\\
&= C_1(B'_3+B'_4x_3)(A'_2+A'_4x_3) - C'_2(B_1+B'_2x_3)(A'_2+A'_4x_3) \\ &  \; \; \; \,- C'_3 (B'_3+B'_4x_3)(A_1+A'_3x_3) + C'_4 (B_1+B'_2x_3)(A_1+A'_3x_3).
\end{split}
\end{equation}

Generically $-\frac{B'_3}{B'_4}$ and $-\frac{A'_2}{A'_4}$ are not roots of $g$, so functions $g$ and $f$ have the same roots. We know that $f$ has opposite sign on 0 and 1. If $g$ also has opposite sign on 0 and 1 this would imply that $g$ can have at most one root in $(0,1)$ as it is a polynomial of degree at most two. We show that this actually happens. The pmNE on the facets $x_3=0$ and $x_3=1$ (\autoref{lemma: conditions pmNE candidates}) and our two assumptions give the following relations on the signs of the payoffs
\begin{align*}
        x_3 = 0: \quad & \sgn A_1 \neq \sgn A_2 \quad \sgn B_1 \neq \sgn B_3 \\
        x_3 = 1: \quad &\sgn A_3 \neq \sgn A_4 \quad \sgn B_2 \neq \sgn B_4 \\
        \text{assumed}: \quad & \sgn A_1 \neq \sgn A_3 \quad \sgn B_1 \neq \sgn B_2.
\end{align*}
In particular, observe that $\sgn(B_3-B_1) = \sgn B_3$, $\sgn(A_2-A_1) = \sgn(A_2)$ and so forth.
It holds that 
\[
g(0) = B'_3A'_2f(0) = (B_3-B_1)(A_2-A_1)f(0).\]
We therefore have 
\[
\sgn g(0) =\sgn (B_3-B_1)\sgn (A_2-A_1)\sgn f(0)= \sgn (B_3)\sgn(A_2)\sgn f(0)\]
and 
\[
g(1) = (B'_3+B'_4)(A'_2+A'_4)f(1) = (B_4-B_2)(A_4-A_3)f(1),
\]
implying that 
\[
\sgn g(1) = \sgn(B_4) \sgn(A_4) \sgn f(1)=  \sgn(B_3) \sgn(A_2) \sgn f(1).
\]
So to conclude, observe
\[
\sgn g(0)\sgn g(1) = (\sgn B_3 \sgn A_2)^2\sgn f(0)\sgn f(1) = \sgn f(0)\sgn f(1),
\]
implying that $g$ also has opposite sign on $0$ and 1. As $g$ is a polynomial of degree at most two, it has at most one root in $(0,1)$, which shows there is at most one tmNE.  \end{proof}

\begin{lemma}\label{lemma: 6 pmNE not generic}
$(2,2,2)$-games with $\lvert \mathcal{N} \cap \mathcal{F}_2 \rvert = 6$ are non-generic. 
\end{lemma}

\begin{proof}
By \autoref{lemma: conditions pmNE candidates}, the existence of 6 pmNE candidates gives constraints on the signs of the payoff entries. The fact that the 6 candidates are actual Nash equilibria gives additional constraints. For example, let $(x_{1}', x_{2}',0)$ be the Nash equilibrium on the facet $x_3 = 0$. Then $\sigma_1(x_{2}',0) = \sigma_2(0, x_{1}') = 0$, which gives
\begin{align*}
    x_{2}' &= \frac{A_1}{A_1-A_2}, \quad x_{1}' = \frac{B_1}{B_1-B_3}.
\end{align*}
Finally we need $\sigma_3(x_{1}',x_{2}') \leq 0$ so
\[
\frac{A_2B_3C_1 - A_2B_1C_2 - A_1B_3C_3 + A_1B_1C_4}{(A_1-A_2)(B_1-B_3)} \leq 0. 
\]
By also considering the other five facets, we obtain the following six inequalities
\begin{equation}\label{equationspmNE}
    \begin{aligned}
    &\frac{A_2B_3C_1 - A_2B_1C_2 - A_1B_3C_3 + A_1B_1C_4}{(A_1-A_2)(B_1-B_3)} \leq 0, \\
    &\frac{A_4B_4C_1 - A_4B_2C_2 - A_3B_4C_3 + A_3B_2C_4}{(A_3-A_4)(B_2-B_4)} \geq 0, \\
    &\frac{A_3B_1C_2 - A_1B_2C_2 - A_3B_3C_1 + A_1B_4C_1}{(A_1-A_3)(C_1 - C_2)} \leq 0, \\
    &\frac{A_4B_1C_4 - A_2B_2C_4 - A_4B_3C_3 + A_2B_4C_3}{(A_2-A_4)(C_3 - C_4)} \geq 0, \\
    &\frac{A_1B_2C_3 - A_2B_2C_1 - A_3B_1C_3 + A_4B_1C_1}{(B_1-B_2)(C_1 - C_3)} \leq 0, \\
    &\frac{A_1B_4C_4 - A_2B_4C_2 - A_3B_3C_4 + A_4B_3C_2}{(B_3-B_4)(C_2 - C_4)} \geq 0.
    \end{aligned}
\end{equation}
Denote the numerators of the left-hand side of \eqref{equationspmNE} by $N_1, N_2, \ldots, N_6$.

\begin{enumerate}[wide]
    \item \underline{Assume $\sgn(A_1) = \sgn(B_1)$} and consider the identity, which can be checked by expanding:
    \[
    C_3 C_4 N_3 - C_1 C_3 N_6 + C_2 C_4 N_5 - C_1 C_2 N_4 = 0.
    \] Our goal is to show that all four summands $C_3C_4 N_3, -C_1 C_3 N_6, C_2C_4 N_5$ and $-C_1 C_2 N_4$ have the same sign, therefore all of them have to be 0. This implies the games are non-generic. Here and in the cases below, the formulas for $\sgn(N_i)$ hold whenever $N_i \neq 0$. We get, combining with the relations on the signs,
 \[
 \sgn(N_3) =-\sgn((A_1-A_3)(C_1 - C_2)) = -\sgn(A_1)\sgn(C_1).
 \]
 Similarly we obtain
 \begin{equation}
     \begin{split}
         \sgn(N_4) & = \sgn(A_2)\sgn(C_3),\\
         \sgn(N_5) & =- \sgn(B_1)\sgn(C_1), \\
         \sgn(N_6)& = \sgn(B_3)\sgn(C_2).
     \end{split}
 \end{equation}
 From the sign patterns we also get
 \[
 \sgn(C_3 C_4) = \sgn(C_1 C_3) = \sgn (C_2 C_4) =\sgn (C_1 C_2) = -1.
 \]
 Thus we see that
 \begin{equation}
     \begin{split}
    \sgn(C_3 C_4 N_3) &= -\sgn(N_3) = \sgn(A_1)\sgn(C_1),\\
    \sgn(-C_1C_3 N_6) &= \phantom{-}\sgn(N_6) = \sgn(B_3)\sgn(C_2),\\
    \sgn (C_2 C_4 N_5) &= -\sgn(N_5) = \sgn(B_1)\sgn(C_1),\\
    \sgn(-C_1C_2 N_4) & = \phantom{-}\sgn(N_4) = \sgn(A_2)\sgn(C_3).
    \end{split}
 \end{equation}
Since $\sgn(A_1) = \sgn(B_1)$, we see that all four summands in the identity are 0, so the games are non-generic.

\item \underline{Assume $\sgn(A_1) = \sgn(C_1)$} and observe the identity 
 \[
 B_2B_4N_1 - B_1B_3N_2 + B_3 B_4 N_5 - B_1B_2N_6 = 0.
 \]
As before we get $\sgn(B_2B_4)= \sgn(B_1B_3) = \sgn(B_3B_4) = \sgn(B_1B_2) = -1$ and
 \begin{equation}
     \begin{split}
    \sgn (B_2B_4N_1) &=-\sgn(N_1)= \sgn(A_1)\sgn(B_1), \\
    \sgn(-B_1B_3N_2) & = \phantom{-}\sgn(N_2)  = \sgn(A_3)\sgn(B_2),\\
    \sgn(B_3B_4N_5) & = -\sgn(N_5) = \sgn(B_1)\sgn(C_1),\\
    \sgn(-B_1B_2N_6) &= \phantom{-}\sgn(N_6) = \sgn(B_3)\sgn(C_2).
    \end{split}
 \end{equation}
If we assume that $\sgn(A_1)=\sgn(C_1)$ again all four summands have to be 0.

\item \underline{Assume $\sgn(B_1) = \sgn(C_1)$}
and consider the identity
\[
A_3A_4N_1 - A_1A_2N_2 + A_2A_4N_3 - A_1A_3N_4 = 0.
\]
We have $\sgn(A_3A_4) = \sgn(A_1A_2) = \sgn(A_2A_4) = \sgn(A_1A_3) = -1$ and
\begin{equation}
     \begin{split}
    \sgn(A_3A_4N_1) &= -\sgn(N_1) = \sgn(A_1)\sgn(B_1),\\
    \sgn(-A_1A_2N_2) &= \phantom{-}\sgn(N_2) = \sgn(A_3)\sgn(B_2),\\
    \sgn(A_2A_4N_3) &= -\sgn(N_3) = \sgn(A_1)\sgn(C_1),\\
    \sgn(-A_1A_3N_4) &= \phantom{-}\sgn(N_4) = \sgn(A_2)\sgn(C_3).
    \end{split}
 \end{equation}
 Again all four summands of the identity have the same sign, so they have to be 0.
\end{enumerate} 

The three cases $\sgn(A_1) = \sgn(B_1)$, $\sgn(A_1) = \sgn(C_1)$ and $\sgn(B_1) = \sgn(C_1)$ exhaust all possibilities because two of three signs always agree. Hence, we are done.
\end{proof}

\begin{theorem}\label{max nr NE 3 player}
    The maximum number of Nash equilibria of generic $3$-player binary games is $\mu(3)=9$.
\end{theorem}
\begin{proof}
As remarked after \autoref{separatebound222}, using the fact that the number of Nash equilibria is generically odd, it suffices to show that games with 11 Nash equilibria are non-generic. As mentioned before, it suffices to exclude the cases $(4,5,2)$, $(3,6,2)$ and $(4,6,1)$. The first case is excluded in \autoref{lemma: opposite}, the second and third are excluded in \autoref{lemma: 6 pmNE not generic}.

Lastly, we show that the set of games with 9 Nash equilibria has indeed positive measure. Consider the game $X$, found by a simple computer search, with the following payoff matrices:
\[
    X^{(1)} = \begin{bmatrix}[cc|cc]
    0 &  0 &  0 & 0 \\
    1 & -1 & -4 & 1
\end{bmatrix}, \qquad
X^{(2)} = \begin{bmatrix}[cc|cc]
    0 &  3 & 0 & -2 \\
    0 & -3 & 0 &  4
\end{bmatrix}, \qquad
X^{(3)} = \begin{bmatrix}[cc|cc]
    0 & 0 &  5 & -1 \\
    0 & 0 & -2 &  2
\end{bmatrix}.
\]
We show that this game has 9 Nash equilibria: 4 pure Nash equilibria, 4 pmNE and 1 tmNE. The pure Nash equilibria are, in the notation of \autoref{def: mixed strategy tuple},
\[
((0,1), (1,0), (1,0)), \; ((1,0), (0,1), (1,0)), \; ((1,0), (1,0), (0,1)), \; ((0,1), (0, 1), (0, 1)).
\]
The signs of the payoffs imply that there are 6 pmNE candidates. Now, for $1 \leq i \leq 6$, let $N_i$ be as in the proof of \autoref{lemma: 6 pmNE not generic} and note that for these payoffs we have $N_1 > 0, N_2 > 0, N_3 < 0, N_4 > 0, N_5 < 0$ and $N_6 < 0$. So the four pmNE candidates on the facets $x_3 = 1, x_2 = 0, x_2 = 1, x_1 = 0$ are actually pmNE and the two others are not. Lastly, the points of the Nash equilibrium scheme can be computed numerically using \texttt{Macaulay2} \cite{M2}: 
\begin{align*}
    & ((0.393377,0.606623),(12.3788,-11.3788),(0.719348,0.280652)), \\ &((0.847364,0.152636),(0.121175,0.878825),(0.34219,0.65781)).
\end{align*}

Only the second point lies in the product of the probability simplices, so we have just one tmNE.

To conclude that the set of games with 9 Nash equilibria has positive measure, it suffices to show that perturbing the payoffs of this game slightly does not change the number of Nash equilibria. As the existence of pure Nash equilibria and pmNE candidates only depends on the signs of the normalised payoffs, which are all non-zero for the game $X$, perturbing its coefficients slightly does not change the number of pure Nash equilibria and pmNE candidates. As all $N_i$ for $1 \leq i \leq 6$ (in the notation of the proof of \autoref{lemma: 6 pmNE not generic}) are non-zero, the number of pmNE will also remain unchanged. As the Nash equilibrium scheme consists of two points and $c(2,2,2) = 2$, the Nash equilibrium scheme is reduced. By the Implicit Function Theorem, it follows that perturbing the payoffs slightly does not change the number of totally mixed Nash equilibria: the one equilibrium in the open cube persists and the other point of the scheme moves continuously too and stays outside the closed cube. 
\end{proof}

For later reference, we also record the following.

\begin{lemma}\label{remark: 450 impossible}
    $(2,2,2)$ games with $(n_0, n_2, n_3) = (4,5,0)$ are non-generic.
\end{lemma}
\begin{proof}
    In the notation of the proof of \autoref{lemma: 6 pmNE not generic}, we have
    \begin{align*}
    & C_3 C_4 N_3 - C_1 C_3 N_6 + C_2 C_4 N_5 - C_1 C_2 N_4 = 0, \\
        & B_2B_4N_1 - B_1B_3N_2 + B_3B_4N_5 - B_1B_2N_6 = 0, \\
        & A_3A_4N_1 - A_1A_2N_2 + A_2A_4N_3 - A_1A_3N_4 = 0.
    \end{align*}
    By the proof of \autoref{lemma: 5 or 6 pmne implies 0 4 pure} we know the existence of 5 pmNE candidates implies that there are 6 such candidates. Without loss of generality, we assume $A_1 > 0$ and then the conditions on the signs of the payoffs imply $A_2 < 0, A_3 < 0, A_4 > 0$. So the only possible pure Nash equilibria are $(0,1,0), (0,0,1), (1,0,0)$ and $(1,1,1)$. Note that
    \begin{align*}
    (0,1,0) \text{ is an NE } \iff & B_1 > 0 \text{ and }C_3 < 0, \\
    (0,0,1) \text{ is an NE } \iff & B_2 < 0 \text{ and }C_1 > 0, \\
    (1,0,0) \text{ is an NE } \iff & B_3 < 0 \text{ and }C_2 < 0, \\
    (1,1,1) \text{ is an NE } \iff & B_4 > 0 \text{ and }C_4 > 0.
\end{align*}
So in case of 4 pure Nash equilibria, we have $B_1 > 0,B_2 < 0, B_3 < 0, B_4 > 0$ and $C_1 > 0, C_2 < 0, C_3 < 0, C_4 > 0$.
    We distinguish between cases according to which facet contains no pmNE. If $x_3 = 0$ or $x_3 = 1$ does not have one, then all terms in \[
    C_3 C_4 N_3 + C_2 C_4 N_5 - C_1 C_2 N_4 - C_1 C_3 N_6
    \] are non-negative, so $N_3 = N_4 = N_5 = N_6 = 0$. If $x_2 = 0$ or $x_2 = 1$ does not have a pmNE, then all terms in $B_2B_4N_1 - B_1B_3N_2 + B_3B_4N_5 - B_1B_2N_6$ are non-negative, so $N_1 = N_2 = N_5 = N_6 = 0$. Finally, if $x_1 = 0$ or $x_1 = 1$ does not have a pmNE, then all terms in $A_3A_4N_1 - A_1A_2N_2 + A_2A_4N_3 - A_1A_3N_4$ are non-negative, so $N_1 = N_2 = N_3 = N_4 = 0$. We conclude such games are non-generic.
\end{proof}

\subsection{Games with six non-pure Nash equilibria}\label{refute hertling}

In this subsection we show that the set of $(2,2,2)$ games with $|\mathcal{N}\cap \mathcal{F}_2|+|\mathcal{N}\cap \mathcal{F}_3| = 6$ has positive measure. Assuming $n_2=4$ pmNE and $n_3=2$ tmNE we must have $n_0 \in \{1,3\}$ by parity. We first
exclude $n_0=3$ and then give an explicit example with $n_0=1$. 
\begin{lemma}\label{lemma: 342 non-generic}
    The set of $(2,2,2)$ games with $(n_0, n_2, n_3) = (3,4,2)$ has measure zero.
\end{lemma}
\begin{proof}
Consider the set of games with $(n_0, n_2, n_3) = (3,4,2)$. Following the proof of \autoref{lemma: opposite}, we must be in Case II. Without loss of generality we have pmNE on the facets $x_3 = 0$, $x_3=1$, $x_2 = 0$ and $x_2 = 1.$ By \autoref{lemma: conditions pmNE candidates}, we get the following conditions on the payoffs
\begin{align*}
        x_3 = 0\colon \quad & \sgn A_1 \neq \sgn A_2 \quad \sgn B_1 \neq \sgn B_3 \\
        x_3 = 1\colon \quad &\sgn A_3 \neq \sgn A_4 \quad \sgn B_2 \neq \sgn B_4 \\
        x_2 = 0\colon \quad & \sgn A_1 \neq \sgn A_3 \quad \sgn C_1 \neq \sgn C_2  \\
        x_2 = 1\colon \quad & \sgn A_2 \neq \sgn A_4 \quad \sgn C_3 \neq \sgn C_4.
\end{align*}
As there are two tmNE, we can derive restrictions on the signs. If $\sgn B_1 \neq \sgn B_2$, \autoref{lemma: opposite} gives at most one tmNE, a contradiction; by symmetry the same holds if $\sgn C_1 \neq \sgn C_3$. Hence \[
\sgn B_1 = \sgn B_2 \text{ and }\sgn C_1 = \sgn C_3.\]
This determines all signs up to the choice of $\sgn A_1, \sgn B_1, \sgn C_1$. 

Once a vertex is assumed to be a pure Nash equilibrium, all signs are fixed. For example, $(0,0,0)$ is a pure Nash equilibrium in this setup if and only if $A_1, A_4, B_1, B_2, C_1 , C_3$ are negative and $A_2, A_3, B_3, B_4, C_2, C_4$ are positive. This distribution of signs of the payoffs also implies that $(0,0,0)$ is the only pure Nash equilibrium. So the configuration $(3,4,2)$ is non-generic.
\end{proof} 

\begin{lemma}\label{lemma: 1 4 2}
    The set of $(2,2,2)$-games with $\lvert \mathcal{N} \cap \mathcal{F}_2 \rvert = 4$ and $\lvert \mathcal{N} \cap \mathcal{F}_3 \rvert = 2$ has positive measure.
\end{lemma}
\begin{proof}
Consider the game with payoff tensors
\[
    X^{(1)} = \begin{bmatrix}[cc|cc]
    0 & 0 &  0  &  0\\
    -16 & 15   & 11 & -6
\end{bmatrix}, \qquad
X^{(2)} = \begin{bmatrix}[cc|cc]
     0 &  -2  &0 &  -9  \\
     0&  16& 0 & 4
\end{bmatrix}, \qquad
X^{(3)} = \begin{bmatrix}[cc|cc]
     0 &  0&  -3& -16   \\
    0 &  0& 13&  3
\end{bmatrix}. 
\]
This game has 1 pure Nash equilibrium, 4 pmNE and 2 tmNE (the tmNE are computed numerically using \texttt{Macaulay2}):
\begin{align*}
    & ((1,0), (1,0), (1,0)), \\
    & ((13/16, 3/16), (1,0), (11/27,16/27)), \\
    & ((8/9, 1/9), (15/31, 16/31), (1,0)),\\
    & ((3/19, 16/19), (0,1), (2/7,5/7)), \\
    & ((4/13, 9/13), (6/17,11/17), (0,1)), \\
    & ((0.618574,0.381426),(0.738285,0.261715),(0.453733,0.546267)), \\
    & ((0.353644,0.646356),(0.33625,0.66375),(0.0583843,0.941616)). 
    \end{align*}
By the same reasoning as in the proof of \autoref{max nr NE 3 player}, perturbing the payoffs of this game slightly does not change the number of pure Nash equilibria, pmNE and tmNE. This proves the statement.
\end{proof}

\subsection{Maximal configurations for generic 3-player binary games}

In this subsection, we establish upper bounds on the possible Nash equilibrium configurations for 3-player binary games. We represent each configuration by a triple $(n_0, n_2, n_3)$ and equip the set of possible configurations with the componentwise partial order. 

\begin{lemma}\label{lemma: upper bounds nash config}
    Every Nash equilibrium configuration $(n_0, n_2, n_3)$ of a generic 3-player binary game is less than or equal to one of the following: 
    \[
(0,5,0), \; (1,4,2), \; (4,4,1), \; (4,3,2).
    \]
\end{lemma}
\begin{proof}
    Let $(n_0, n_2, n_3)$ be the Nash equilibrium configuration of a generic 3-player binary game. Throughout the proof, we implicitly use the bounds $n_3 \leq 2, n_2 \leq 6, n_1 = 0, n_0 \leq 4$ (see \autoref{separatebound222}) and the fact that $n_3 +n_2 + n_0$ is odd and less than or equal to 9 (see \autoref{max nr NE 3 player}). We distinguish cases according to the number of pmNE.
    \begin{enumerate}
        \item $n_2 = 6$: By \autoref{lemma: 6 pmNE not generic}, these games are non-generic.
        \item $n_2 = 5$: By \autoref{lemma: 5 or 6 pmne implies 0 4 pure}, we have $n_0 \in \{0,4\}$. \autoref{remark: 450 impossible} implies $n_0 = 0$. So $(n_0, n_2, n_3) \leq (0,5,2)$. By \autoref{lemma: opposite}, it follows that $(n_0, n_2, n_3) \leq (0,5,0)$.
        \item $n_2 = 4$: If $n_3 = 2$ then, as we excluded the case $(3,4,2)$ in \autoref{lemma: 342 non-generic}, it follows that $(n_0, n_2, n_3) = (1,4,2)$. If $n_3 \leq 1$, then $(n_0, n_2, n_3) \leq (4,4,1)$.
        \item $n_2 \leq 3$: In this case, $(n_0, n_2, n_3) \leq (4,3,2)$. \qedhere
    \end{enumerate}
\end{proof}

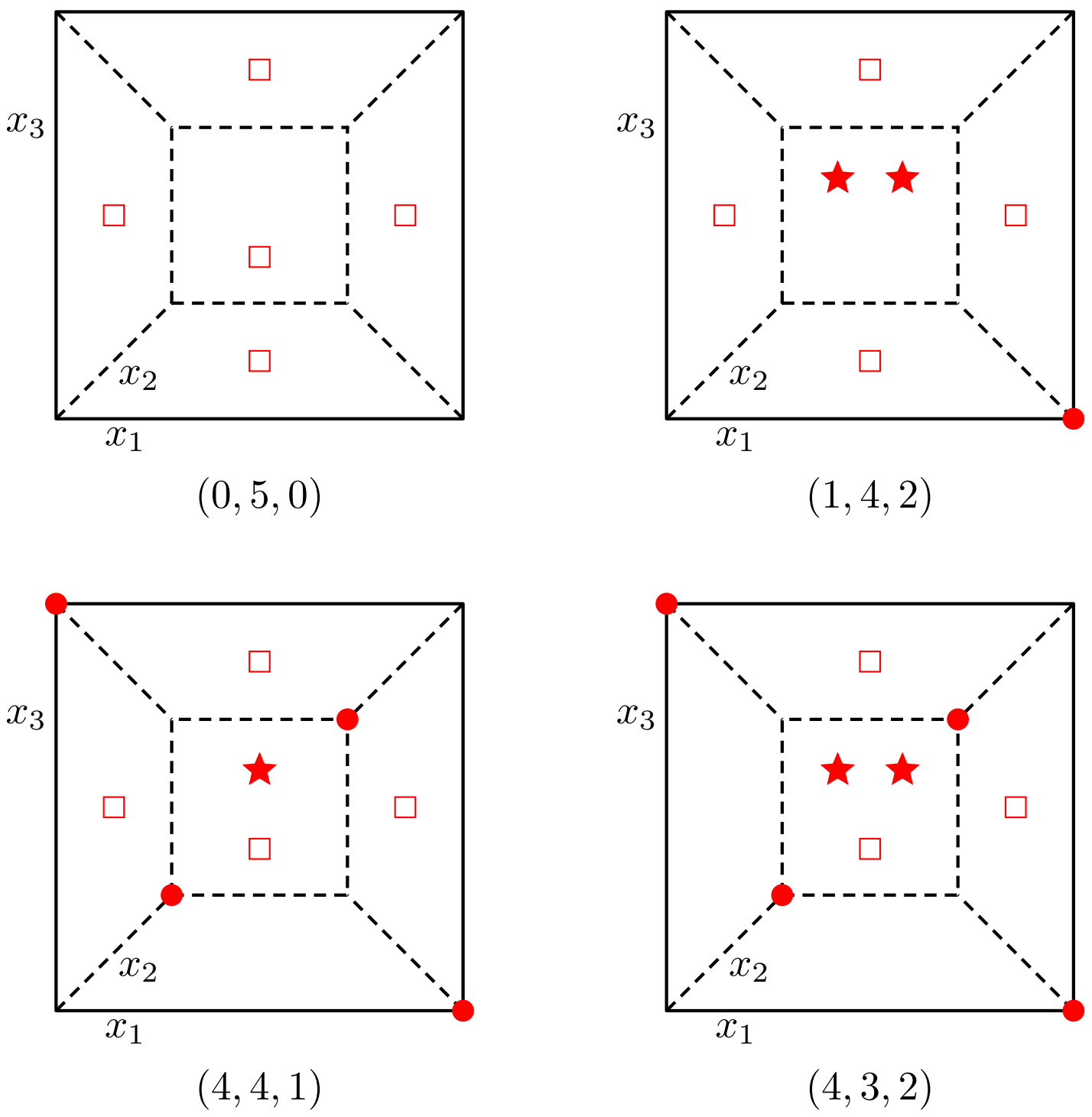
\begin{figure}[htbp]
\centering
\begin{tikzpicture}[schlegel]
\begin{scope}[shift={(0,6.4)}]
    \schlegelcube{$(0,5,0)$}
    \pmNE{x1=0,x1=1,x2=1,x3=0,x3=1}
\end{scope}
\begin{scope}[shift={(6.6,6.4)}]
    \schlegelcube{$(1,4,2)$}
    \NE{A}
    \pmNE{x1=0,x1=1,x3=0,x3=1}
    \tmNE{t1,t2}
\end{scope}
\begin{scope}
    \schlegelcube{$(4,4,1)$}
    \NE{A,a,al,D}
    \pmNE{x1=0,x1=1,x2=1,x3=1}
    \tmNE{t}
\end{scope}
\begin{scope}[shift={(6.6,0)}]
    \schlegelcube{$(4,3,2)$}
    \NE{A,a,al,D}
    \pmNE{x1=1,x2=1,x3=1}
    \tmNE{t1,t2}
\end{scope}
\end{tikzpicture}
\caption{Upper bounds on Nash equilibrium configurations, drawn on Schlegel diagrams of the cube. The outer region is the facet $x_2=0$, which contains no pmNE, and the inner square is the facet $x_2=1$. Pure Nash equilibria are drawn as dots (\textcolor{red}{$\bullet$}), pmNE as squares (\textcolor{red}{$\scriptstyle\square$}), and tmNE, which lie in the interior of the cube, as stars (\textcolor{red}{$\scriptstyle\bigstar$}).}
\label{fig:upperboundconfig}
\end{figure}

See \autoref{fig:upperboundconfig} for visual representations of the four maximal configurations.
It is not too difficult to show that all four configurations are indeed attained among generic games. For example, for $(1,4,2)$ this is \autoref{lemma: 1 4 2}, for $(4,4,1)$ this is the proof of \autoref{max nr NE 3 player}, for $(4,3,2)$ the facet games in \autoref{example: game with 45} (see \autoref{rem:facet_games432}) and for $(0,5,0)$ one can take $(A_1,\dots,A_4)=(-2,1,2,-1)$,
$(B_1,\dots,B_4)=(1,-2,-2,1)$ and $(C_1,\dots,C_4)=(1,-1,-1,1)$.

\section{4-player binary games}\label{sec:4player}

\subsection{Upper bound}

Using the results of the previous section, we show that generic 4-player binary games have at most 45 Nash equilibria. Hence $\mu(4) \leq 45$.
The proof idea has been obtained with the assistance of AI and only uses the upper bounds in \autoref{lemma: upper bounds nash config} and the fact that $c(2,2,2,2) = 9$.
    \begin{proposition}\label{lemma: 2222 upper bound 45}
    Generic 4-player binary games have at most 45 Nash equilibria.
\end{proposition}
\begin{proof}
    Let $X$ be a generic 4-player binary game. For every facet $F$ of $[0,1]^4$, let $n_0^F, n_2^F, n_3^F$ be the number of pure Nash equilibria, pmNE and tmNE of the 3-player game on $F$. Every Nash equilibrium of $X$ on a facet $F$ is a Nash equilibrium of the 3-player game on $F$. The game on every facet of a generic game is generic, so \autoref{lemma: upper bounds nash config} applies. Now let 
    \[
    w(n_0^F, n_2^F, n_3^F) \coloneqq \frac{n_0^F}{4} + \frac{n_2^F}{2} + n_3^F.
    \]
    As $w$ is strictly monotone in the component-wise order, its maximum over all configurations is attained at one of the upper bounds in \autoref{lemma: upper bounds nash config}. In particular, we get $w= 2.5$, $4.25$, $4$ and $4.5$ for
$(0,5,0)$, $(1,4,2)$, $(4,4,1)$ and $(4,3,2)$. As the Nash equilibria of $X$ in $\mathcal{N} \cap \mathcal{F}_0$ lie in four facets, the ones in $\mathcal{N} \cap \mathcal{F}_2$ in two and the ones in $\mathcal{N} \cap \mathcal{F}_3$ in only one, summing $w(n_0^F, n_2^F, n_3^F)$ over all facets of $[0,1]^4$ gives an upper bound on the number of Nash equilibria of $X$ in $\mathcal{F}_0 \cup \mathcal{F}_2 \cup \mathcal{F}_3$. Since $X$ is generic, $\mathcal{N} \cap \mathcal{F}_1$ is empty. Since $c(2,2,2,2) = 9$, we obtain that the number of Nash equilibria of $X$ is less than or equal to
    \begin{align}\label{equation: 45 upper bound}
        \sum_{F} w(n_0^F, n_2^F, n_3^F) + 9 \leq 8\cdot 4.5 + 9 = 45.
    \end{align}
    This proves the statement.
\end{proof}

\begin{remark}\label{rem:facet_games432}
Inspecting the proof of \autoref{lemma: 2222 upper bound 45} we get a stronger statement. Namely, for a generic game with 45 Nash equilibria, equality has to hold in Equation \eqref{equation: 45 upper bound}, so $w = \frac{9}{2}$ for every facet. This means that in such a game every facet has the configuration $(4,3,2)$, so $(n_0,n_2,n_3,n_4)=(8,12,16,9)$.
\end{remark}

\subsection{A symmetric game with \texorpdfstring{$45$}{45} Nash equilibria}

We explain how to algorithmically construct examples of a game with $45$ Nash equilibria. We have four players, each with a strategy set $\{1,2\}$ and we assume that the payoff entry for every player's first strategy is 0. We label the entries of the payoff tensors using the pure strategies as follows
\begin{equation}\label{equation: labeling the 2x2x2x2 tensor}
    \begin{bmatrix}[cc|cc||cc|cc]
        1111 & 1211 & 1121 & 1221 & 1112 & 1212 & 1122 & 1222 \\
        2111 & 2211 & 2121 & 2221 & 2112 & 2212 & 2122 & 2222
    \end{bmatrix}
\end{equation}
so player $1,2,3,4$ index the rows, columns, inner blocks $[\ |\ ]$ and outer block $[\ |\!|\ ]$, respectively. Each player has a normalised payoff tensor 
\begin{equation}\label{equation: four player payoffs}
    \begin{split}
    &X^{(1)} =
    \begin{bmatrix}[cc|cc||cc|cc]
          0 &   0 &   0 &   0 &   0 &   0 &   0 &   0 \\
        A_1 & A_2 & A_3 & A_4 & A_5 & A_6 & A_7 & A_8
    \end{bmatrix} \\
    &X^{(2)} =
    \begin{bmatrix}[cc|cc||cc|cc]
        0 & B_1 & 0 & B_3 & 0 & B_5 & 0 & B_7 \\
        0 & B_2 & 0 & B_4 & 0 & B_6 & 0 & B_8
    \end{bmatrix} \\
    &X^{(3)} =
    \begin{bmatrix}[cc|cc||cc|cc]
        0 & 0 & C_1 & C_3 & 0 & 0 & C_5 & C_7 \\
        0 & 0 & C_2 & C_4 & 0 & 0 & C_6 & C_8
    \end{bmatrix} \\
    &X^{(4)} =
    \begin{bmatrix}[cc|cc||cc|cc]
        0 & 0 & 0 & 0 & D_1 & D_3 & D_5 & D_7 \\
        0 & 0 & 0 & 0 & D_2 & D_4 & D_6 & D_8
    \end{bmatrix}.
    \end{split}
\end{equation}

\begin{example}\label{example: game with 45}
Consider the game with payoffs
\begin{equation*}
    \begin{split}
    &X^{(1)} =
    \begin{bmatrix}[cc|cc||cc|cc]
        0 &  0 &  0 & 0 &  0 & 0 & 0 &  0 \\
        2 & -3 & -2 & 1 & -5 & 7 & 3 & -2
    \end{bmatrix} \\
    &X^{(2)} =
    \begin{bmatrix}[cc|cc||cc|cc]
        0 &  2 & 0 & -3 & 0 & -2 & 0 &  1 \\
        0 & -5 & 0 &  7 & 0 &  3 & 0 & -2
    \end{bmatrix} \\
    &X^{(3)} =
    \begin{bmatrix}[cc|cc||cc|cc]
        0 & 0 &  2 & -5 & 0 & 0 & -3 &  7 \\
        0 & 0 & -2 &  3 & 0 & 0 &  1 & -2
    \end{bmatrix} \\
    &X^{(4)} =
    \begin{bmatrix}[cc|cc||cc|cc]
        0 & 0 & 0 & 0 &  2 & -2 & -5 &  3 \\
        0 & 0 & 0 & 0 & -3 &  1 &  7 & -2
    \end{bmatrix}.
    \end{split}
\end{equation*}
This game has the following 45 Nash equilibria, written as $(x_1,\dots,x_4)$, where $x_i$ is the probability that player $i$ plays its second strategy.
\begin{enumerate}[wide]
    \item Pure NE (8):\small
    \begin{gather*}
    (1,0,0,0),\; (0,0,0,1),\; (0,0,1,0),\; (0,1,0,0), \\
    (1,1,1,0),\; (1,1,0,1),\; (1,0,1,1),\; (0,1,1,1).
    \end{gather*}\normalsize
    \item On $2$-dimensional faces (12):\small
    \begin{gather*}
    (\tfrac{2}{7},\tfrac{2}{5},0,0),\; (\tfrac{2}{5},0,0,\tfrac{2}{7}),\; (0,0,\tfrac{2}{7},\tfrac{2}{5}),\; (0,\tfrac{2}{7},\tfrac{2}{5},0), \\
    (\tfrac{1}{3},\tfrac{3}{5},1,1),\; (\tfrac{3}{5},1,1,\tfrac{1}{3}),\; (1,1,\tfrac{1}{3},\tfrac{3}{5}),\; (1,\tfrac{1}{3},\tfrac{3}{5},1), \\
    (\tfrac{5}{8},1,\tfrac{3}{4},0),\; (1,\tfrac{3}{4},0,\tfrac{5}{8}),\; (\tfrac{3}{4},0,\tfrac{5}{8},1),\; (0,\tfrac{5}{8},1,\tfrac{3}{4}).
    \end{gather*}\normalsize
    \item On $3$-dimensional faces (16):
    \begin{gather*}
    (0,\tfrac{7+\sqrt5}{22},\tfrac{20-2\sqrt5}{95},\tfrac{25+\sqrt5}{62}),\; (\tfrac{7+\sqrt5}{22},\tfrac{20-2\sqrt5}{95},\tfrac{25+\sqrt5}{62},0), \\
    (0,\tfrac{7-\sqrt5}{22},\tfrac{20+2\sqrt5}{95},\tfrac{25-\sqrt5}{62}),\; (\tfrac{7-\sqrt5}{22},\tfrac{20+2\sqrt5}{95},\tfrac{25-\sqrt5}{62},0), \\
    (\tfrac{20-2\sqrt5}{95},\tfrac{25+\sqrt5}{62},0,\tfrac{7+\sqrt5}{22}),\; (\tfrac{25+\sqrt5}{62},0,\tfrac{7+\sqrt5}{22},\tfrac{20-2\sqrt5}{95}), \\
    (\tfrac{20+2\sqrt5}{95},\tfrac{25-\sqrt5}{62},0,\tfrac{7-\sqrt5}{22}),\; (\tfrac{25-\sqrt5}{62},0,\tfrac{7-\sqrt5}{22},\tfrac{20+2\sqrt5}{95}), \\
    (\tfrac{1}{6},\tfrac{18}{31},1,\tfrac{8}{11}),\; (\tfrac{18}{31},1,\tfrac{8}{11},\tfrac{1}{6}),\; (1,\tfrac{8}{11},\tfrac{1}{6},\tfrac{18}{31}),\; (\tfrac{8}{11},\tfrac{1}{6},\tfrac{18}{31},1), \\
    (\tfrac{2}{7},\tfrac{1}{2},1,\tfrac{1}{2}),\; (\tfrac{1}{2},1,\tfrac{1}{2},\tfrac{2}{7}),\; (1,\tfrac{1}{2},\tfrac{2}{7},\tfrac{1}{2}),\; (\tfrac{1}{2},\tfrac{2}{7},\tfrac{1}{2},1).
    \end{gather*}\normalsize
    \item Totally mixed (9), rounded to four decimals:\footnotesize
    \begin{gather*}
    (0.2214,0.2214,0.2214,0.2214),\, (0.4431,0.4431,0.4431,0.4431),\,
    (0.8155,0.8155,0.8155,0.8155), \\
    (0.0933,0.4373,0.0933,0.4373),\, (0.4373,0.0933,0.4373,0.0933),\,
    (0.3351,0.5204,0.6223,0.4108),\\ (0.5204,0.6223,0.4108,0.3351),\,
    (0.6223,0.4108,0.3351,0.5204),\, (0.4108,0.3351,0.5204,0.6223)\text{\normalsize}.
    \qedhere
    \end{gather*}
\end{enumerate}
\end{example}

Given a 4-player binary game, it is easy to (numerically) compute its set of Nash equilibria.
The most basic way of finding a game with many Nash equilibria is to do a hill climbing search. This means we start with random normalised payoffs and in each iteration nudge the payoffs in some direction. If the number of Nash equilibria does not drop, we continue with the next iteration. If it drops, we return to the previous game.

\begin{remark}
A modified version of this hill climbing method was used to find our first example of a game with 45 Nash equilibria. In that method, all 32 normalised payoffs were varied which is what made it computationally expensive and it required a lot of iterations. It was split into multiple phases. The signs of the normalised payoffs were first fixed to give us $n_0 = 8$. Afterwards $n_3 = 16$, $n_2 = 12$ and $n_4 = 9$ were satisfied separately in this order, using a different variant of hill climbing.
\end{remark}

We can find a game with 45 Nash equilibria in a much quicker way if we assume all 4 players have the same normalised payoffs up to a certain symmetry, reducing the number of parameters to consider to only 8. The use of such a symmetry was suggested by an AI coding assistant; we shall now explain this symmetry.

First, for any player, its normalised payoffs are indexed by the set of its opponents who play the second strategy for this payoff to occur. 
Imagine that the players are placed in a cycle $1 \to 2 \to 3 \to 4 \to 1$. In this cycle, each player has a player in front of it, a player in the middle (opposite to it) and a player behind it. For example, relative to player $4$, player $1$ is the front player, $2$ is the middle player and $3$ is the back player. 

For each normalised payoff $A_1,\ldots, D_8$ we first identify the player $i$ the payoff corresponds to. Then we determine the set of opponents of player $i$ who play the second strategy for this payoff to occur and see where in the cycle they are relative to the player $i$. For instance, the normalised payoff $A_3$ of player $1$ is played when player 3 is the only opponent who plays the second strategy (look at the Equation \eqref{equation: four player payoffs}) and player 3 is the middle player relative to player 1. So the set of opponents relative to the cycle which need to play the second strategy for $A_3$ to occur is $\{\text{middle}\}$. For another example, look at the payoff $D_6$. We focus on player 4, the payoff $D_6$ is obtained when its opponents player 1 and player 3 play the second strategy. So the set of the opponents relative to the cycle needed for $D_6$ is $\{\text{back}, \text{ front}\}.$
We shall impose the condition that two normalised payoffs out of $A_1,A_2, \ldots, D_8$ are the same if their sets of opponents relative to the cycle, that need to play the second strategy for the payoff to occur, are the same. For example $A_5$ and $C_3$ both have the sets given by $\{\text{back}\}$, therefore we impose $A_5 = C_3$. All     conditions that we impose using this rule are 
\[
\begin{aligned}
A_1 &= B_1 = C_1 = D_1,
&\qquad A_5 &= B_2 = C_3 = D_5,\\
A_2 &= B_3 = C_5 = D_2,
& A_6 &= B_4 = C_7 = D_6,\\
A_3 &= B_5 = C_2 = D_3,
& A_7 &= B_6 = C_4 = D_7,\\
A_4 &= B_7 = C_6 = D_4,
& A_8 &= B_8 = C_8 = D_8,
\end{aligned}
\]
reducing the total number of parameters to consider from 32 to 8. The game in \autoref{example: game with 45} respects this symmetry. A hill climb in this parameter space finds extremal games much quicker.

\subsection{Semialgebraic solver}

As in \autoref{sec:3player}, let us denote the probability that player $i$ plays its second strategy by $x_i \in [0,1]$ for $i\in [4]$, so we identify the mixed strategy tuple $p = (p^{(1)}, p^{(2)}, p^{(3)}, p^{(4)}) \in \Delta_1 \times \Delta_1 \times \Delta_1 \times \Delta_1 $ with $x\in [0,1]^4$ where $x_i = p^{(i)}_2$. We also call $x \in [0,1]^4$ a mixed strategy tuple.
For $i\in [4]$ we define a polynomial $\sigma_i$ which is the expected payoff of player $i$ given that it plays its second pure strategy. Following the notation $\bar{x_i}\coloneqq1-x_i$, we get
\small
\begin{equation}
\begin{aligned}
\sigma_1(x_2,x_3,x_4)
&= A_1\bar{x}_2\bar{x}_3\bar{x}_4
+ A_2x_2\bar{x}_3\bar{x}_4
+ A_3\bar{x}_2x_3\bar{x}_4
+ A_4x_2x_3\bar{x}_4\\
&\quad + A_5\bar{x}_2\bar{x}_3x_4
+ A_6x_2\bar{x}_3x_4
+ A_7\bar{x}_2x_3x_4
+ A_8x_2x_3x_4,\\[4pt]
\sigma_2(x_3,x_4,x_1)
&= B_1\bar{x}_3\bar{x}_4\bar{x}_1
+ B_2\bar{x}_3\bar{x}_4x_1
+ B_3x_3\bar{x}_4\bar{x}_1
+ B_4x_3\bar{x}_4x_1\\
&\quad + B_5\bar{x}_3x_4\bar{x}_1
+ B_6\bar{x}_3x_4x_1
+ B_7x_3x_4\bar{x}_1
+ B_8x_3x_4x_1,\\[4pt]
\sigma_3(x_4,x_1,x_2)
&= C_1\bar{x}_4\bar{x}_1\bar{x}_2
+ C_2\bar{x}_4x_1\bar{x}_2
+ C_3\bar{x}_4\bar{x}_1x_2
+ C_4\bar{x}_4x_1x_2\\
&\quad + C_5x_4\bar{x}_1\bar{x}_2
+ C_6x_4x_1\bar{x}_2
+ C_7x_4\bar{x}_1x_2
+ C_8x_4x_1x_2,\\[4pt]
\sigma_4(x_1,x_2,x_3)
&= D_1\bar{x}_1\bar{x}_2\bar{x}_3
+ D_2x_1\bar{x}_2\bar{x}_3
+ D_3\bar{x}_1x_2\bar{x}_3
+ D_4x_1x_2\bar{x}_3\\
&\quad + D_5\bar{x}_1\bar{x}_2x_3
+ D_6x_1\bar{x}_2x_3
+ D_7\bar{x}_1x_2x_3
+ D_8x_1x_2x_3.
\end{aligned}
\end{equation}
\normalsize

\begin{remark}
Using the notation of \autoref{corollary: the difference equations} and the identification of mixed strategy tuple $p \in \Delta_1^4$ with $x \in [0,1]^4$, we have that $\sigma_i(x_{-i}) = -\Delta f^{(i)}_{12}(p_{-i})$.
    
\end{remark}

The expected payoff of a player  given that it plays its first strategy is $0$, therefore for every $i \in [4]$ the expected payoff of player $i$ given the mixed strategy tuple $x\in [0,1]^4$ is 
\[
\pi_i(x) = x_i \sigma_i(x_{-i}).
\]
For a mixed strategy tuple $y_{-i}\in [0,1]^3$ of the opponents of player $i\in [4]$, it is thus simple to determine its best response, which is the element $x_i\in [0,1]$ maximising the value of $x_i\sigma_i(y_{-i})$.  If $\sigma_i(y_{-i})>0$ the best response is $x_i = 1$, if $\sigma_i(y_{-i})<0$ the best response is $x_i = 0$ and if $\sigma_i(y_{-i})=0$, any $x_i \in [0,1]$ is a best response and player $i$ is indifferent.

A point $x \in [0,1]^4$ is a Nash equilibrium precisely when for every $i\in [4]$, the point $x_i\in [0,1]$ is a best response to $x_{-i}\in [0,1]^3$.
We can therefore search for Nash equilibria in $[0,1]^4$ by finding the Nash equilibria in the relative interiors of each of the faces of $[0,1]^4$ separately.

\begin{definition}
For $x \in [0,1]^4$ define $\supp(x) \coloneqq \{i\in [4]: 0<x_i<1\}$,
and for any $S\subset [4]$ and $\epsilon \in \{0,1\}^{[4]\setminus S}$ denote the relative interior of the face of $[0,1]^4$ given by $\epsilon$ as $[0,1]^4_{S, \epsilon}$, so
\[
[0,1]^4_{S, \epsilon} = \{x\in [0,1]^4 : \supp(x) = S\text{ and } x_j = \epsilon_j\text{ for all } j\in [4]\setminus S\}.
\]
\end{definition}

We therefore have that $x \in [0,1]^4_{S,\epsilon}$ is a Nash equilibrium if and only if for every $i \in S$ we have $\sigma_i(x_{-i}) = 0$ and for every $i \in [4] \setminus S$ it holds $(2\epsilon_i-1)\sigma_i(x_{-i})\geq 0$ (so if $\epsilon_i = x_i = 1$ then $\sigma_i(x_{-i})\geq 0$ and if $\epsilon_i = x_i = 0$ then $\sigma_i(x_{-i})\leq 0$).

This characterisation already gives us the first idea on how to compute the set of Nash equilibria for generic binary games: There are finitely many pairs $(S, \epsilon)$, for each one we solve $|S|$ equations with $|S|$ unknowns $x_i$ with $i \in S$ (the variables $x_i$ for $i\in [4]\setminus S$ are fixed to be $x_i = \epsilon_i$). We generically expect to get finitely many solutions and for each of them we check if $(2\epsilon_i -1)\sigma_i(x_{-i})\geq 0$ is satisfied for every $i\in [4]\setminus S$. 

\subsubsection{Solving a system on each face}

For each $S \subset [4]$ and $\epsilon \in \{0,1\}^{[4]\setminus S}$ we need to solve the system of equations $\sigma_i(x_S, \epsilon) = 0$ for $i \in S$, so let us study such systems.

For $0 \leq n \leq 4$ we have a system of $n$ equations and $n$ unknowns given by 
\[
\sigma_i(x_{i+1}, x_{i+2}, \ldots, x_n, x_1, \ldots, x_{i-1}) = \sum_{T \subset \{1,\ldots, i-1, i+1, \ldots, n\}}C^i_T\prod_{j \in T}x_j,
\]
where $C^i_T \in \RR.$ In particular, for $n = 0$ we get the empty system, for $n = 1$ we get 
\begin{equation}\label{equation: n = 1}
   \sigma_1 = A'_1, 
\end{equation}
for $n = 2$
\begin{equation}\label{equation: n =2}
    \begin{split}
        \sigma_1(x_2) &= A'_1 + A'_2x_2 \\
        \sigma_2(x_1) & = B'_1 + B'_2 x_1,
    \end{split}
\end{equation}
for $n = 3$
\begin{equation}\label{equation: n = 3}
    \begin{split}
        \sigma_1(x_2,x_3) &= A'_1 + A'_2x_2+A'_3x_3+A'_4x_2x_3 \\
        \sigma_2(x_3,x_1) & = B'_1 + B'_2 x_3+B'_3x_1+B'_4x_3x_1\\ 
        \sigma_3(x_1,x_2) & = C'_1 + C'_2 x_1+C'_3x_2+C'_4x_1x_2,
    \end{split}
\end{equation}
and finally $n = 4$
\begin{equation}\label{equation: n = 4}
    \begin{split}
        \sigma_1(x_2,x_3,x_4) &= A'_1 + A'_2x_2+A'_3x_3+A'_4x_4+A'_5x_2x_3+A'_6x_2x_4+A'_7x_3x_4 + A'_8x_2x_3x_4 \\
        \sigma_2(x_3,x_4,x_1) &= B'_1 + B'_2x_3+B'_3x_4+B'_4x_1+B'_5x_3x_4+B'_6x_3x_1+B'_7x_4x_1 + B'_8x_3x_4x_1\\ 
        \sigma_3(x_4,x_1,x_2)&= C'_1 + C'_2x_4+C'_3x_1+C'_4x_2+C'_5x_4x_1+C'_6x_4x_2+C'_7x_1x_2 + C'_8x_4x_1x_2\\
        \sigma_4(x_1,x_2,x_3)&= D'_1 + D'_2x_1+D'_3x_2+D'_4x_3+D'_5x_1x_2+D'_6x_1x_3+D'_7x_2x_3 + D'_8x_1x_2x_3.
    \end{split}
\end{equation}
As in \autoref{sec:proofMu3=9}, the primed letters are the coefficients after expanding $\sigma_i$. For example, in \eqref{equation: n = 4} we have $A'_1 = A_1$, $A'_2 = A_2 - A_1$ and $A'_5 = A_1 - A_2 - A_3 + A_4$, where $A_1, \dots, A_4$ are the payoffs in \eqref{equation: four player payoffs}.

Notice that for $n \in \{0,1,2,3,4\}$ the system of $n$ equations is the same as the system to compute the tmNE of a binary $n$ player game with normalised payoffs for the first strategy equal to 0. We  explain how to solve such systems.
\begin{enumerate}[wide]
\item First, to solve System \eqref{equation: n = 1} we have either that any $x_1 \in [0,1]$ is a solution if $A'_1 = 0$ or else no solutions exist. This is another way of saying that a generic binary game can never have Nash equilibria in the interiors of edges.
\item To solve System \eqref{equation: n =2} we solve the two linear equations.
\item For the System \eqref{equation: n = 3} we use equations $\sigma_1$ and $\sigma_2$ to express $x_1$ and $x_2$ in terms of $x_3$, substitute it into $\sigma_3$ and clear the denominators to get a single-variable quadratic polynomial in $x_3$. Thus
\[
x_2 = -\frac{A'_1+A'_3x_3}{A'_2+A'_4x_3}, \qquad x_1 = -\frac{B'_1+B'_2x_3}{B'_3+B'_4x_3}
\]
and 
\begin{equation}
\begin{split}
    P(x_3) &= C'_1(A'_2+A'_4x_3)(B'_3+B'_4x_3)-C'_2(B'_1+B'_2x_3)(A'_2+A'_4x_3) \\
    &-C'_3(A'_1+A'_3x_3)(B'_3+B'_4x_3)+C'_4(A'_1+A'_3x_3)(B'_1+B'_2x_3)
\end{split}
\end{equation}
\item Lastly, the case $n = 4$. Consider System \eqref{equation: n = 4}. If we treat equations $\sigma_1$, $\sigma_2$ and $\sigma_3$ as having $x_4$ constant we get, following the procedure of the system for $n =3$, a quadratic polynomial in $x_3$ which has as coefficients polynomials in $x_4$ of degree at most 3. Let us call it $Q(x_3,x_4)$. Second, if we treat $\sigma_1,\sigma_2$ and $\sigma_4$ as having $x_3$ constant, we analogously get a polynomial in $x_4$, called $R(x_3,x_4)$, and compute their Sylvester determinant $\Res(Q,R)$, which is a polynomial of degree 13 in $x_4$.
In particular, when we isolate $x_2$ from $\sigma_1$ and $x_1$ from $\sigma_2$ we get 
\begin{align*}
x_2 &= -\frac{A'_1+A'_3x_3+A'_4x_4+A'_7x_3x_4}{A'_2+A'_5x_3+A'_6x_4+A'_8x_3x_4} \eqqcolon -\frac{\num_{A'}(x_3,x_4)}{\denom_{A'}(x_3,x_4)} \\
x_1 &= - \frac{B'_1+B'_2x_3+B'_3x_4+B'_5x_3x_4}{B'_4+B'_6x_3+B'_7x_4+B'_8x_3x_4} \eqqcolon -\frac{\num_{B'}(x_3,x_4)}{\denom_{B'}(x_3,x_4)}.
\end{align*}
We thus get the polynomials $Q$ and $R$
\small
\begin{align*}
        Q(x_3,x_4) \coloneqq + & C'_1\denom_{A'}(x_3,x_4)\denom_{B'}(x_3,x_4) + C'_2\denom_{A'}(x_3,x_4)\denom_{B'}(x_3,x_4)x_4 \\
        - & C'_3\denom_{A'}(x_3,x_4)\num_{B'}(x_3,x_4) - C'_4\num_{A'}(x_3,x_4)\denom_{B'}(x_3,x_4) \\
        - & C'_5\denom_{A'}(x_3,x_4)\num_{B'}(x_3,x_4)x_4 - C'_6\num_{A'}(x_3,x_4)\denom_{B'}(x_3,x_4)x_4 \\
        + & C'_7\num_{A'}(x_3,x_4)\num_{B'}(x_3,x_4) + C'_8\num_{A'}(x_3,x_4)\num_{B'}(x_3,x_4)x_4  \\
        &= Q_2(x_4)x_3^2 + Q_1(x_4)x_3+ Q_0(x_4),\\
        R(x_3,x_4) \coloneqq + & D'_1\denom_{A'}(x_3,x_4)\denom_{B'}(x_3,x_4) -  D'_2\denom_{A'}(x_3,x_4)\num_{B'}(x_3,x_4) \\
        - & D'_3\num_{A'}(x_3,x_4)\denom_{B'}(x_3,x_4) + D'_4\denom_{A'}(x_3,x_4)\denom_{B'}(x_3,x_4)x_3 \\
        + & D'_5\num_{A'}(x_3,x_4)\num_{B'}(x_3,x_4) - D'_6\denom_{A'}(x_3,x_4)\num_{B'}(x_3,x_4)x_3 \\
        - & D'_7\num_{A'}(x_3,x_4)\denom_{B'}(x_3,x_4)x_3 + D'_8\num_{A'}(x_3,x_4)\num_{B'}(x_3,x_4)x_3 \\
        &= R_3(x_4)x_3^3+R_2(x_4)x_3^2+ R_1(x_4)x_3 + R_0(x_4).
\end{align*}
\normalsize
We then get a Sylvester matrix, whose determinant is the resultant of the two polynomials $Q(x_3,x_4)$ and $R(x_3,x_4)$ viewed as polynomials in $x_3$ with coefficients in $\RR[x_4]$. It has the property that the single-variable polynomials $Q$ and $R$ vanish together or both of their leading terms vanish, precisely when the resultant vanishes, so we are interested in the roots of $\Res(Q,R).$ So
\[S(x_4)\coloneqq\Res_{x_3}(Q,R)(x_4) = \det \begin{pmatrix}
    Q_2(x_4) & Q_1 (x_4) & Q_0(x_4) & 0 & 0 \\
    0 & Q_2(x_4) & Q_1(x_4) & Q_0(x_4) & 0 \\ 0 & 0 &  Q_2(x_4) & Q_1(x_4) & Q_0(x_4)\\
    R_3(x_4)& R_2(x_4) & R_1(x_4) & R_0 (x_4) & 0  \\
    0 &  R_3(x_4)& R_2(x_4) & R_1(x_4) & R_0 (x_4)
\end{pmatrix}.
\]
\end{enumerate}
\begin{remark}
The degree of $Q_i$ for $i \in \{0,1,2\}$ is 3 and the degree of each $R_i$ is 2. Therefore the total degree of $S(x_4)$ is at most $3\cdot 3 + 2 \cdot 2 = 13.$ Writing $S(x_4)$ symbolically in terms of $A'_1,\ldots, D'_8$ requires a lot of terms: On average, each $Q_i$ has $\frac{128}{3}$ terms and each $R_i$ has $\frac{128}{4} = 32$ terms. Therefore in a typical product of the determinant we have around $(\frac{128}{3})^3\cdot 32^2$ terms, which is almost $80$ million. But it is not a problem to compute the polynomial $S(x_4)$ for any specific numeric choice of normalised payoffs.
\end{remark}
\begin{remark}
Generically, 4 of the 13 roots of $S(x_4)$ do not come from solutions of the original system. If the numerator and the denominator in the formula for $x_2$ vanish at the same point $(x_3,x_4)$, then $Q(x_3,x_4) = R(x_3,x_4) = 0$, although in general there is no corresponding solution of the system. The same holds for the formula giving $x_1$. Thus $S(x_4)$ is divisible by \[
\Res_{x_3}\big(A'_1+A'_3x_3+A'_4x_4+A'_7x_3x_4,\; A'_2+A'_5x_3+A'_6x_4+A'_8x_3x_4\big)\]
and \[ \Res_{x_3}\big(B'_1+B'_2x_3+B'_3x_4+B'_5x_3x_4,\; B'_4+B'_6x_3+B'_7x_4+B'_8x_3x_4\big), \]
which are polynomials of degree 2 in $x_4$. The remaining factor of $S(x_4)$ has degree $13 - 4 = 9$, which coincides with $c(2,2,2,2) = 9$. Roots of $S(x_4)$ at which a denominator vanishes are discarded.
\end{remark}

To conclude, we calculate the Nash equilibria by solving the corresponding systems from \eqref{equation: n = 1} to \eqref{equation: n = 4} and check for every solution $x$ with $S = \supp(x)$ whether $(2\epsilon_i -1)\sigma_i(x_{-i})\geq 0$ is satisfied for every $i\in [4]\setminus S$ and $0<x_i<1$ for $i\in S$. We call a Nash equilibrium $x$ with support $S$ regular if the Jacobian $\big(\frac{\partial \sigma_i}{\partial x_j}(x)\big)_{i, j\in S}$ is invertible and the inequalities $(2x_i - 1)\sigma_i(x_{-i}) \geq 0$ are strict for every $i \in [4] \setminus S$. For the purposes of the solver, we consider a game generic if all its Nash equilibria are regular and all of the inequalities are strict. By the implicit function theorem, every Nash equilibrium of such a game persists under small perturbations of the payoffs.

\begin{theorem}\label{theorem: maximum is 45}
    The set of games of format $(2,2,2,2)$ having exactly 45 Nash equilibria has positive measure.
\end{theorem}

\begin{proof}
    Consider the game in \autoref{example: game with 45}. For each Nash equilibrium $y$ with support  $S  = \supp(y)$ we compute the Jacobian $\big(\frac{\partial \sigma_i}{\partial x_j}(y)\big)_{i, j\in S}$ and see that it is invertible. Therefore, by the implicit function theorem, in a small enough neighbourhood of the payoffs, the perturbed system with $x_i = y_i$ fixed for $i \notin S$ has a unique root $y'$ near $y$, and we can take the neighbourhood small enough such that $0<y'_j<1$ for $j \in S$.
    We also compute the sign of $\sigma_i (y)$ for $i\notin S$ and see that it is non-zero, hence $\sigma_i(y')$ remains non-zero with the same sign as $\sigma_i(y)$ in a small enough neighbourhood of the payoffs. Therefore $y'$ is a Nash equilibrium of the perturbed game. By \autoref{lemma: 2222 upper bound 45} the set of Nash equilibria is of cardinality 45 in some open neighbourhood of the game in \autoref{example: game with 45}, excluding a measure 0 set.
\end{proof}
In particular, the conjecture of Hertling and Vujić
\cite[Conjecture 4.5]{hertling2026maximal} is false.
\begin{corollary}
We have $\mu(4) = 45$.
\end{corollary}

\printbibliography

@article{nash1951noncooperative,
  title = {Non-Cooperative Games},
  volume = {54},
  ISSN = {0003-486X},
  DOI = {10.2307/1969529},
  number = {2},
  journal = {The Annals of Mathematics},
  publisher = {JSTOR},
  author = {Nash,  John},
  year = {1951},
  month = Sep,
  pages = {286--295}
}

@article{abo2025vector,
  title = {A vector bundle approach to Nash equilibria},
  volume = {175},
  ISSN = {0196-8858},
  DOI = {10.1016/j.aam.2025.103028},
  journal = {Advances in Applied Mathematics},
  publisher = {Elsevier BV},
  author = {Abo,  Hirotachi and Portakal,  Irem and Sodomaco,  Luca},
  year = {2026},
  month = Apr,
  pages = {103028}
}

@misc{stacks-project,
    shorthand    = {Stacks},
    author       = {The {Stacks Project Authors}},
    title        = {\textit{Stacks Project}},
    howpublished = {\url{https://stacks.math.columbia.edu}},
    year         = {2026},
  }

@article{vidunas2017counting,
  title = {Counting Derangements and Nash Equilibria},
  volume = {21},
  ISSN = {0219-3094},
  DOI = {10.1007/s00026-017-0344-2},
  number = {1},
  journal = {Annals of Combinatorics},
  publisher = {Springer Science and Business Media LLC},
  author = {Vidunas,  Raimundas},
  year = {2017},
  month = Feb,
  pages = {131–152}
}

@article{wilson1971computing,
  title = {Computing Equilibria of $N$-Person Games},
  volume = {21},
  ISSN = {1095-712X},
  DOI = {10.1137/0121011},
  number = {1},
  journal = {SIAM Journal on Applied Mathematics},
  publisher = {Society for Industrial \& Applied Mathematics (SIAM)},
  author = {Wilson,  Robert},
  year = {1971},
  month = Jul,
  pages = {80–87}
}

@article{Harsanyi1973Oddness,
  title = {Oddness of the number of equilibrium points: A new proof},
  volume = {2},
  ISSN = {1432-1270},
  DOI = {10.1007/bf01737572},
  number = {1},
  journal = {International Journal of Game Theory},
  publisher = {Springer Science and Business Media LLC},
  author = {Harsanyi,  J. C.},
  year = {1973},
  month = Dec,
  pages = {235–250}
}

@article{mckelvey1997maximal,
  title = {The Maximal Number of Regular Totally Mixed Nash Equilibria},
  volume = {72},
  ISSN = {0022-0531},
  DOI = {10.1006/jeth.1996.2214},
  number = {2},
  journal = {Journal of Economic Theory},
  publisher = {Elsevier BV},
  author = {McKelvey,  Richard D. and McLennan,  Andrew},
  year = {1997},
  month = Feb,
  pages = {411–425}
}

@phdthesis{jahani2024advanced,
  author  = {Jahani, Sahar},
  title   = {{Advanced Game Theory Applications: Equilibrium Enumeration for $2 \times 2 \times 2$ Games and Empirical Game-Theoretic Analysis of a Pricing Game}},
  school  = {London School of Economics and Political Science},
  type    = {{PhD} thesis},
  address = {London, UK},
  year    = {2024},
  month   = Dec,
  doi     = {10.21953/lse.00004921},
}

@article{mixeddiscriminants,
  title = {Mixed discriminants},
  volume = {274},
  ISSN = {1432-1823},
  DOI = {10.1007/s00209-012-1095-8},
  number = {3-4},
  journal = {Mathematische Zeitschrift},
  publisher = {Springer Science and Business Media LLC},
  author = {Cattani,  Eduardo and Cueto,  María Angélica and Dickenstein,  Alicia and Di Rocco,  Sandra and Sturmfels,  Bernd},
  year = {2013},
  month = Nov,
  pages = {761–778}
}

@book{harris1992algebraic,
  title = {Algebraic Geometry},
  ISBN = {9781475721898},
  DOI = {10.1007/978-1-4757-2189-8},
  series = {Graduate Texts in Mathematics},
  number = {133},
  publisher = {Springer New York},
  author = {Harris,  Joe},
  year = {1992}
}

@article{hertling2026maximal,
  title = {Maximal number of mixed Nash equilibria in generic games where each player has two pure strategies},
  volume = {55},
  ISSN = {1432-1270},
  DOI = {10.1007/s00182-026-01020-1},
  eid = {48},
  journal = {International Journal of Game Theory},
  publisher = {Springer Science and Business Media LLC},
  author = {Hertling,  Claus and Vujić,  Matija},
  year = {2026},
  month = Nov 
}

@unpublished{hexagon:2612.00188v1,
  title={{The Exact Maximum Number of Regular Nash Equilibria in $2\times 2\times 2\times 2$ Games is 45}},
  author={Be{\v{s}}evi{\'c}, Ivan},
  year={2026},
  note={\href{https://hexagonmath.org/2612.00188v1}{\texttt{hexagon:2612.00188v1}}}
}

@book{mumford1999redbook,
  title = {The Red Book of Varieties and Schemes},
  ISBN = {9783540460213},
  DOI = {10.1007/b62130},
  series = {Lecture Notes in Mathematics},
  number = {1358},
  publisher = {Springer Berlin Heidelberg},
  author = {Mumford,  David},
  year = {1999}
}

@book{gelfand1994discriminants,
  title = {Discriminants,  Resultants,  and Multidimensional Determinants},
  ISBN = {9780817647711},
  DOI = {10.1007/978-0-8176-4771-1},
  publisher = {Birkhäuser Boston},
  author = {Gelfand,  Israel M. and Kapranov,  Mikhail M. and Zelevinsky,  Andrei V.},
  note = {2008 reprint},
  year = {1994}
}

@book{sturmfels2002solving,
  title = {{Solving Systems of Polynomial Equations}},
  ISBN = {9781470424572},
  DOI = {10.1090/cbms/097},
  series = {CBMS Regional Conference Series in Mathematics},
  number = {97},
  publisher = {American Mathematical Society},
  author = {Sturmfels,  Bernd},
  year = {2002},
  month = Sep 
}

@misc{zenodo.24729824,
  doi = {10.5281/zenodo.24729824},
  author = {Be{\v{s}}evi{\'c},  Ivan},
  title = {Disproving the Hertling--Vujić Conjecture on Maximal Mixed Nash Equilibria: $43 \leq \mu(4; 2, 2, 2, 2) \leq 45$ and Universal Upper Bounds for All $m \geq 4$},
  publisher = {Zenodo},
  year = {2026},
  copyright = {Creative Commons Attribution 4.0 International}
}

@book{Laraki2019,
  title = {Mathematical Foundations of Game Theory},
  ISSN = {2191-6675},
  DOI = {10.1007/978-3-030-26646-2},
  series = {Universitext},
  publisher = {Springer International Publishing},
  author = {Laraki,  Rida and Renault,  Jér\^ome and Sorin,  Sylvain},
  year = {2019}
}

@misc{neuhaus2026nashtopes,
  doi = {10.48550/ARXIV.2610.29889},
  author = {Neuhaus,  Elke and Portakal,  Irem and Sodomaco,  Luca and Tung,  Katherine},
  title = {Nashtopes and their A-discriminants},
  publisher = {arXiv},
  year = {2026},
  copyright = {Creative Commons Attribution 4.0 International}
}

@misc{M2,
    author       = {Grayson, Daniel R. and Stillman, Michael E.},
    title        = {{Macaulay2}, a software system for research in algebraic geometry},
    howpublished = {Available at \url{https://macaulay2.com}}
}
\end{document}